\documentclass[10pt,a4paper]{article}
\usepackage[margin=2.5cm]{geometry}
\usepackage{amsmath,amssymb,amsthm,amsfonts,mathtools}
\usepackage{booktabs,microtype,enumitem}
\usepackage[labelsep=period]{caption}
\usepackage{xcolor}
\usepackage[hyphens]{url}
\usepackage[colorlinks=true,linkcolor=blue,citecolor=blue,urlcolor=blue]{hyperref}
\usepackage[colorlinks=true,linkcolor=blue,citecolor=blue,urlcolor=blue]{hyperref}
\hypersetup{pdftitle={The hypergraph Oberwolfach problem and the wreath conjecture},
pdfsubject={The hypergraph Oberwolfach problem and the wreath conjecture}}
\setlist[enumerate]{itemsep=0pt,topsep=3pt}
\usepackage{xurl}

\newtheorem{theorem}{Theorem}[section]
\newtheorem{lemma}[theorem]{Lemma}
\newtheorem{proposition}[theorem]{Proposition}
\newtheorem{corollary}[theorem]{Corollary}
\numberwithin{equation}{section}

\newcommand{\arxiv}[1]{\href{https://arxiv.org/abs/#1}{arXiv:#1}}
\newcommand{\K}{K_n^{(k)}}
\newcommand{\Cyc}{C^{(k)}}
\newcommand{\Z}{\mathbb Z}
\newcommand{\eps}{\varepsilon}

\title{The hypergraph Oberwolfach problem and the wreath conjecture}
\author{
  Liangdong Fan\thanks{\scriptsize\raggedright School of Mathematics, Nanjing University, Nanjing 210093, P.R. China. Email: \href{mailto:liangdongfan@smail.nju.edu.cn}{\textcolor{black}{\texttt{liangdongfan@smail.nju.edu.cn}}}.}
  \and
Yongchun Lu\thanks{\scriptsize\raggedright  Corresponding author.
Department of Mathematics, Shanghai University, Shanghai, China.
Alfr\'ed R\'enyi Institute of Mathematics, Budapest, Hungary.
Email: \texttt{luyongchun@shu.edu.cn}.}}

\date{}

\begin{document}
\maketitle

\begin{abstract}
The hypergraph Oberwolfach problem asks whether the complete $k$-uniform hypergraph $K_n^{(k)}$ can be decomposed into copies of a given tight cycle factor, that is, a spanning union of vertex-disjoint tight cycles. Here, the edges of a tight cycle are the sets of $k$ consecutive vertices in a cyclic order of its vertices. Such a factor has $n$ edges, so a decomposition can exist only if $n$ divides $\binom nk$. For $k=2$, this is the classical Oberwolfach problem, which Glock, Joos, Kim, K\"uhn and Osthus [J.~Eur.\ Math.\ Soc.\ \textbf{23} (2021), 2511--2547] solved for all sufficiently large $n$. Keevash and Staden [J.~Combin.\ Theory Ser.~B \textbf{152} (2022), 281--318] extended this result to arbitrary lists of $2$-factors.

We prove the hypergraph counterpart in this paper. For every fixed $k\ge3$ and all sufficiently large $n$ such that $n$ divides $\binom nk$, the hypergraph $K_n^{(k)}$ can be decomposed into any prescribed list of $\binom nk/n$ tight cycle factors whose cycles all have length at least $k+2$. When the factors are copies of a single one, this confirms a conjecture of Ehard and Joos [Trans.\ Amer.\ Math.\ Soc.\ \textbf{375} (2022), 7035--7119]. In particular, $K_n^{(k)}$ then has a decomposition into tight Hamilton cycles, as conjectured by Bailey and Stevens.

In the 1970s, Baranyai and Katona conjectured that $K_n^{(k)}$ can be decomposed into wreaths without any divisibility assumption on $n$. A wreath is obtained by going around a cyclic order of the vertices and repeatedly taking the next $k$ vertices as an edge, until the first edge is reached again. It is a perfect matching if $k$ divides $n$ and a tight Hamilton cycle if $k$ and $n$ are coprime. The wreath conjecture thus extends Baranyai's theorem on decompositions into perfect matchings to all $n$. We prove this conjecture for every fixed $k\ge3$ and all sufficiently large $n$.

We deduce the above results from a more general theorem. For every fixed $k\ge3$ and $0<\beta\le1$, there exists $\eps>0$ such that every sufficiently large $kM$-regular $k$-uniform hypergraph on $n$ vertices with minimum codegree at least $(1-\eps)n$ can be decomposed into any prescribed list of $M$ tight cycle factors on $n$ vertices, provided that at least $\beta nM$ vertices, counted over the whole list, lie on cycles of length at least $k+2$. We show by an example that this condition cannot simply be dropped. For the lists in our first result, every packing of at most $cn$ of the prescribed factors in $K_n^{(k)}$ extends to a decomposition into the full list, where $c>0$ depends only on $k$. This linear bound is best possible up to a constant factor.
\end{abstract}

\vspace{-1.6em}
\begin{quotation}
\small
\setlength{\parskip}{0pt}
\noindent\textbf{2020 MSC.} 05C65, 05C70, 05C45.

\noindent\textbf{Keywords.} Hypergraph decompositions, tight cycle factors, Oberwolfach problem, Bailey--Stevens conjecture, Ehard--Joos conjecture, Baranyai--Katona wreath conjecture.
\end{quotation}
\section{Introduction}
Decomposing a graph or hypergraph into edge-disjoint copies of prescribed smaller or sparser structures is a problem with a long history in combinatorics. Two classical examples go back to the nineteenth century. In 1847, Kirkman~\cite{Kir} determined for which $n$ the complete graph $K_n$ can be decomposed into triangles. Three years later he posed his famous schoolgirl problem, which in graph-theoretic terms asks for a decomposition of $K_{15}$ into triangles that can be grouped into classes, each covering every vertex exactly once. The same question for general $n$ remained open for more than a century, until Ray-Chaudhuri and Wilson~\cite{RW} showed that the answer is positive exactly when $n\equiv3\pmod6$. In 1892, Walecki showed that $K_n$ can be decomposed into Hamilton cycles whenever $n$ is odd (see~\cite{Als}).

The Oberwolfach problem, posed by Ringel in 1967 (see~\cite{Guy}), contains both examples as special cases. A \emph{$2$-factor} is a graph in which every vertex has degree $2$, so each of its components is a cycle. Given a $2$-factor $F$ on $n$ vertices, the problem asks whether $K_n$ can be decomposed into copies of $F$. Since every vertex has degree $2$ in $F$ and degree $n-1$ in $K_n$, this requires $n$ to be odd, and such a decomposition then consists of $(n-1)/2$ copies of $F$. If all components of $F$ are triangles, we obtain the schoolgirl problem in its general form. If $F$ has only one component, then $F$ is a Hamilton cycle and the answer is given by Walecki's theorem.

More than a hundred papers have been devoted to the Oberwolfach problem and its variants (see the survey~\cite{GKO}). Alspach, Schellenberg, Stinson and Wagner~\cite{ASSW} solved the case in which all cycles of $F$ have the same length, and Traetta~\cite{Tra} settled the case of two cycles. Bryant and Scharaschkin~\cite{BSch} gave a complete solution for infinitely many values of $n$. For every odd $n\le100$ and every $2$-factor $F$ on $n$ vertices, the complete graph $K_n$ can be decomposed into copies of $F$, unless $F$ consists of a $4$-cycle and a $5$-cycle or of two triangles and a $5$-cycle~\cite{DFHMR,Mes,SDTBD}. In a related direction, Bryant, Horsley and Pettersson~\cite{BHP} proved a conjecture of Alspach, which states that, for odd $n$, the edges of $K_n$ can be partitioned into cycles of any prescribed lengths between $3$ and $n$, provided that these lengths sum to $\binom n2$. Most of these results rely on algebraic constructions that exploit symmetry, but the general problem resisted such methods for half a century.

Progress on the general problem came from probabilistic methods. The first step was to solve an approximate version, in which one only asks for edge-disjoint copies of $F$ in $K_n$ that together cover all but a small proportion of the edges. This is a special case of general results by Kim, K\"uhn, Osthus and Tyomkyn~\cite{KKOT} and by Ferber, Lee and Mousset~\cite{FLM}, which place many edge-disjoint copies of spanning graphs of bounded degree, such as $2$-factors, in $K_n$. Glock, Joos, Kim, K\"uhn and Osthus~\cite{GJKKO} then solved the Oberwolfach problem for all sufficiently large odd $n$. The generalised Oberwolfach problem asks, for a given list of $2$-factors $F_1,\dots,F_{(n-1)/2}$ on $n$ vertices that need not be isomorphic, whether $K_n$ can be decomposed into copies of $F_1,\dots,F_{(n-1)/2}$. Keevash and Staden~\cite{KS} showed that, for every sufficiently large odd $n$, such a decomposition exists for every list. Both results also extend from $K_n$ to regular graphs. If $G$ is a $D$-regular graph on $n$ vertices, then any decomposition of $G$ into copies of $2$-factors on $n$ vertices consists of $D/2$ copies, so $D$ must be even. For large $n$, the result of~\cite{GJKKO} gives a decomposition of $G$ into copies of any given $2$-factor if $D\ge(1-\eps)n$ for a small constant $\eps>0$, and that of~\cite{KS} gives a decomposition into copies of any list of $2$-factors $F_1,\dots,F_{D/2}$ if $G$ is dense and quasirandom. It was conjectured in~\cite{GJKKO} that, for decompositions into copies of a given $2$-factor, the much weaker condition $D\ge(3/4+\gamma)n$ suffices for every fixed $\gamma>0$. Kang, Methuku and Oviedo~\cite{KMO} recently proved this conjecture, even for decompositions into copies of any list of $2$-factors $F_1,\dots,F_{D/2}$. The constant $3/4$ cannot be lowered, as the case of $2$-factors consisting of triangles shows (see~\cite{GKO}).

In this paper, we study the hypergraph analogue of the generalised Oberwolfach problem. To state it precisely, let $k\ge2$. A \emph{$k$-uniform hypergraph} (or \emph{$k$-graph} for short) consists of a finite set of vertices and a set of $k$-element subsets of it, called edges. We write $\K$ for the complete $k$-graph on $n$ vertices. For a $k$-graph $H$ and a set $S$ of vertices, the \emph{degree} $d_H(S)$ is the number of edges of $H$ that contain $S$. We write $d_H(v)=d_H(\{v\})$ and say that $H$ is \emph{$r$-regular} if every vertex has degree $r$, and \emph{regular} if it is $r$-regular for some $r$. The \emph{minimum codegree} $\delta_{k-1}(H)$ is the smallest value of $d_H(S)$ over all sets $S$ of $k-1$ vertices. A $k$-graph with at least $k+1$ vertices is a \emph{tight cycle} if its vertices can be ordered cyclically so that its edges are precisely the sets of $k$ consecutive vertices. We write $\Cyc_t$ for the tight cycle on $t$ vertices and call $t$ its \emph{length}. A \emph{tight cycle factor} (or simply a \emph{factor}) on a set of $n$ vertices is a union of vertex-disjoint tight cycles covering all $n$ vertices. For $k=2$, tight cycles are ordinary cycles and factors are $2$-factors. A factor consisting of a single cycle is a \emph{tight Hamilton cycle}. Given $k$-graphs $H$ and $F_1,\dots,F_M$, a \emph{packing} of $F_1,\dots,F_M$ in $H$ consists of pairwise edge-disjoint subgraphs $H_1,\dots,H_M$ of $H$ such that $H_i$ is a copy of $F_i$ for every $i$. A packing is a \emph{decomposition} of $H$ into $F_1,\dots,F_M$ if every edge of $H$ lies in one of the subgraphs $H_i$. The $k$-graphs $F_1,\dots,F_M$ need not be distinct, and we call them a \emph{list}. A decomposition into tight Hamilton cycles is a \emph{tight Hamilton decomposition}.

The hypergraph analogue of the generalised Oberwolfach problem asks, for a given list of factors on $n$ vertices, whether $\K$ can be decomposed into these factors. Since every factor on $n$ vertices has $n$ edges, such a decomposition consists of exactly
\begin{equation}\label{eq-M0}
 M_0=\frac1n\binom nk=\frac1k\binom{n-1}{k-1}
\end{equation}
factors. In particular, such a decomposition exists only if $M_0$ is an integer. We call such $n$ \emph{admissible}. For $k=2$, this means that $n$ is odd. Before stating our results, we describe previous work on this problem and on related questions.

Decompositions of $\K$ into spanning subgraphs have been studied extensively. Baranyai's celebrated theorem~\cite{B}, which confirmed a conjecture of Sylvester, states that $\K$ can be decomposed into perfect matchings whenever $k$ divides $n$. Besides tight cycles, hypergraphs have several other notions of cycles, and whether $\K$ has a decomposition into Hamilton cycles depends on which notion is used. The least restrictive one is due to Berge. A \emph{Hamilton Berge cycle} consists of a cyclic order $v_1,\dots,v_n$ of the vertices together with distinct edges $e_1,\dots,e_n$ such that $e_i$ contains $v_i$ and $v_{i+1}$ for every $i$, where $v_{n+1}=v_1$. In 1973, Bermond, Germa, Heydemann and Sotteau conjectured that $\K$ has a decomposition into Hamilton Berge cycles whenever $n$ is admissible (see~\cite{KO}). This conjecture is now known to hold with at most finitely many exceptions. The case $k=3$ follows from work by Bermond~\cite{Ber} and Verrall~\cite{Ver}, and K\"uhn and Osthus~\cite{KO} proved the conjecture for all $k\ge4$ and $n\ge30$.

Tight cycles are much more rigid. Tight Hamilton cycles go back to the work of Katona and Kierstead~\cite{KK}. Bailey and Stevens~\cite{BS} conjectured that, for $n\ge5$ and $2\le k\le n-2$, $\K$ has a tight Hamilton decomposition if and only if $n$ is admissible. This conjecture has been verified only in special cases, most of which concern $k=3$ (see~\cite{PT}). Extending earlier results in~\cite{BS}, Meszka and Rosa~\cite{MR} found tight Hamilton decompositions of $K_n^{(3)}$ for all admissible $n\le32$, and then Huo, Zhao, Feng, Yang and Jirimutu~\cite{HZFYJ} extended this to all admissible $n\le46$ except $43$. Saengchampa and Uiyyasathian~\cite{SU} gave a recursive construction, which yields such decompositions for $n=2^m$, $5\cdot2^m$, $7\cdot2^m$ and $11\cdot2^m$ with $m\ge2$. The conjecture of Bailey and Stevens asks for the edges of $\K$ to be split into tight Hamilton cycles. One may instead ask whether all the edges can be arranged along a single closed walk. A \emph{tight Euler tour} of a $k$-graph is a closed walk in which every $k$ consecutive vertices form an edge and every edge appears exactly once in this way. For $\K$, such tours are precisely the universal cycles for $k$-subsets studied by Chung, Diaconis and Graham~\cite{CDG}, who conjectured that they exist for all sufficiently large admissible $n$. Later, Glock, Joos, K\"uhn and Osthus~\cite{GJKO} proved this conjecture.

Glock, K\"uhn and Osthus~\cite{GKO} proposed studying the Oberwolfach problem for arbitrary tight cycle factors, not only for tight Hamilton cycles. They conjectured that, for all sufficiently large admissible $n$, one can decompose $\K$ into copies of any factor whose cycles all have length at least $2k-1$. Ehard and Joos~\cite{EJ} went further and conjectured that length at least $k+2$ suffices.

Several approximate results towards these conjectures were known. Frieze, Krivelevich and Loh~\cite{FKL} for $k=3$ and Bal and Frieze~\cite{BF} for $k\ge4$ showed that, under divisibility assumptions on $n$, almost all edges of a quasirandom $k$-graph, and in particular of $\K$, can be covered by edge-disjoint tight Hamilton cycles. For lists of arbitrary factors, a theorem from~\cite{EJ} on approximate decompositions of quasirandom hypergraphs implies that, for every fixed $0<\gamma<1$ and all sufficiently large $n$, every list of at most $(1-\gamma)M_0$ factors has a packing in $\K$. Joos, K\"uhn and Sch\"ulke~\cite{JKS} showed that, for every fixed $0<\gamma<1/2$ and all sufficiently large $n$, every list of at most $(1-\gamma)M$ factors whose cycles are all sufficiently long in terms of $k$ and $\gamma$ has a packing in every $kM$-regular $k$-graph on $n$ vertices with minimum codegree at least $(1/2+\gamma)n$.

There are also exact results for decompositions into individual tight cycles. Piga and Sanhueza-Matamala~\cite{PS} for $k=3$ and Lo, Piga and Sanhueza-Matamala~\cite{LPS} for general $k$ proved that, for every fixed $\gamma>0$, every sufficiently large $k$-graph on $n$ vertices with minimum codegree at least $(2/3+\gamma)n$ can be decomposed into tight cycles, provided that $k$ divides every vertex degree. For any sufficiently large fixed $\ell$ dividing the number of edges, all cycles can be required to have length $\ell$ once $n$ is sufficiently large in terms of $k$, $\gamma$ and $\ell$. These results do not require the cycles to be grouped into prescribed spanning factors.

For fixed $b\ge k+2$ and all sufficiently large admissible $n$ divisible by $b$, Keevash's theorem on resolvable decompositions~\cite{KII} implies that $\K$ can be decomposed into factors consisting entirely of cycles of length $b$. Indeed, $\Cyc_b$ has $b$ edges and is $k$-regular, so the divisibility conditions for the empty set and for vertices follow from $b\mid n$ and~\eqref{eq-M0}. For $2\le i<k$, the degrees of $i$-sets in $\Cyc_b$ have greatest common divisor one. A set of $i$ consecutive vertices has degree $k-i+1$, while an $i$-set obtained by omitting an interior vertex from $i+1$ consecutive vertices has degree $k-i$. Both counts follow by considering the intervals of length $b-k\ge2$ disjoint from the $i$-set. Uniform weights on the labelled copies give regularity, and completeness gives extendability.

Our first theorem settles the three conjectures on tight cycle factors for all sufficiently large admissible $n$. As in the generalised Oberwolfach problem, the factors may be prescribed independently. We also show that every packing of at most $cn$ of the prescribed factors in $\K$ extends to a decomposition, where $c>0$ depends only on $k$.

\begin{theorem}\label{thm-list}
For every $k\ge3$, there exists $c>0$ such that the following holds for all sufficiently large admissible $n$. Let $F_1,\dots,F_{M_0}$ be factors on $n$ vertices whose cycles all have length at least $k+2$.
\begin{enumerate}
\item[\textup{(i)}] There is a decomposition of $\K$ into $F_1,\dots,F_{M_0}$.
\item[\textup{(ii)}] Every packing of at most $cn$ of the factors $F_1,\dots,F_{M_0}$ in $\K$ can be extended to a decomposition of $\K$ into $F_1,\dots,F_{M_0}$.
\end{enumerate}
\end{theorem}

In Theorem~\ref{thm-list}(i), taking every $F_i$ to be a tight Hamilton cycle gives the conjecture of Bailey and Stevens for all sufficiently large $n$, and taking all $F_i$ to be copies of one factor gives the conjecture of Ehard and Joos, which implies that of Glock, K\"uhn and Osthus.

The assumption on the cycle lengths in Theorem~\ref{thm-list} cannot simply be dropped. Cycles of length $k+1$ behave differently from longer cycles, since $\Cyc_{k+1}$ is the complete $k$-graph on $k+1$ vertices. Hence a factor whose cycles all have length $k+1$ amounts to a partition of the vertex set into $(k+1)$-sets. A decomposition of $\K$ into such factors is a family of partitions into $(k+1)$-sets that together cover every $k$-set exactly once. For $k=2$, the cycles are triangles, and we recover the schoolgirl problem. In general, such a family is called a resolvable design. Keevash~\cite{KII} showed that such designs exist for all large $n$ that satisfy the necessary divisibility conditions. However, mixing cycles of length $k+1$ with longer cycles can cause further divisibility obstructions. Such obstructions were predicted in~\cite{EJ}, and the following example with $k=3$ confirms this for lists of factors.

Let $k=3$ and $n=2^d$ with $d\ge3$, and identify the vertex set with $\mathbb F_2^d$. We first decompose $\K$ into factors whose cycles all have length four. For each two-dimensional subspace $U$ of $\mathbb F_2^d$, the cosets of $U$ partition the vertex set into sets of size four, and placing a copy of $\Cyc_4$ on each coset gives a factor $F_U$. Three distinct vertices $x,y,z$ lie in a common coset of $U$ if and only if $U$ is spanned by $x+y$ and $x+z$, and this coset is then $\{x,y,z,x+y+z\}$. As $\Cyc_4$ is the complete $3$-graph on four vertices, every triple is an edge of exactly one of the factors $F_U$. Hence these factors form a decomposition of $\K$, and in particular $n$ is admissible. Now replace two cycles of length four in one of these factors by a single cycle of length eight. We claim that $\K$ has no decomposition into the resulting list. Suppose otherwise, and let $v_1,\dots,v_8$ be the vertices of the cycle of length eight in this decomposition, in cyclic order. The only edge of this cycle containing both $v_1$ and $v_3$ is $\{v_1,v_2,v_3\}$. All other cycles of the decomposition have length four and are therefore complete, so each of them has either two edges containing $v_1$ and $v_3$ or none. Consequently, an odd number of edges of the decomposition contain both $v_1$ and $v_3$. This is impossible, since these edges are exactly the $n-2$ triples containing $v_1$ and $v_3$, and $n-2$ is even.

The following main theorem implies Theorem~\ref{thm-list}, as we show in Section~\ref{sec-deduce}. For a factor $F$, let $h(F)$ be the number of vertices of $F$ that lie on cycles of length at least $k+2$.

\begin{theorem}\label{thm-main}
For every $k\ge3$ and $0<\beta\le1$, there exist $\eps>0$ and $n_0$ such that the following holds for all $n\ge n_0$. Let $M$ be a positive integer, let $H$ be a $kM$-regular $k$-graph on $n$ vertices with $\delta_{k-1}(H)\ge(1-\eps)n$, and let $F_1,\dots,F_M$ be factors on $n$ vertices such that
\begin{equation}\label{eq-density}
 \sum_{i=1}^Mh(F_i)\ge\beta nM .
\end{equation}
Then $H$ has a decomposition into $F_1,\dots,F_M$.
\end{theorem}


Theorem~\ref{thm-main} also sheds light on the question in~\cite{EJ} of which factors $F$ admit a decomposition of $\K$ into copies of $F$. Indeed, for every fixed $\beta>0$ and all sufficiently large admissible $n$, such a decomposition exists whenever $h(F)\ge\beta n$.

Theorem~\ref{thm-main} also yields a decomposition result for every large $n$, admissible or not. If $n$ is not admissible, then $\K$ has no decomposition into factors, but it may still have a decomposition into smaller structures called wreaths, which we now define. Let $n\ge k$, let $g=\gcd(n,k)$, and consider a cyclic order $v_0,\dots,v_{n-1}$ of $n$ vertices, with indices modulo $n$. The $k$-graph with the edges $\{v_{ik},v_{ik+1},\dots,v_{ik+k-1}\}$ for $0\le i<n/g$ is called a \emph{wreath}. In other words, we go around the cyclic order and take the next $k$ vertices as an edge each time, until we return to the first edge. The edges start at the vertices $v_j$ with $g\mid j$, so every vertex lies in exactly $k/g$ edges of the wreath. A wreath is a perfect matching when $k$ divides $n$, and a tight Hamilton cycle when $g=1$ and $n\ge k+1$. In general, grouping the edges $\{v_j,\dots,v_{j+k-1}\}$ of a tight Hamilton cycle by the residue of $j$ modulo $g$ splits the cycle into $g$ wreaths.

In the 1970s, Baranyai~\cite{B,B2} and Katona~\cite{Kat} conjectured that $\K$ can be decomposed into wreaths for every $n\ge k$. For $k\mid n$, this is Baranyai's theorem. For $n\ge5$ and $2\le k\le n-2$, the wreath conjecture coincides with the conjecture of Bailey and Stevens when $g=1$. Petr and Turek~\cite{PT} reformulated the conjecture in terms of the kernel of a matrix that they call the wreath matrix. Apart from Baranyai's theorem, only special cases were known. We prove the wreath conjecture for every fixed $k\ge3$ and all sufficiently large $n$, again for regular $k$-graphs with large minimum codegree.

\begin{corollary}\label{cor-wreath}
For every $k\ge3$, there exists $\eta>0$ such that the following holds for all sufficiently large $n$.
\begin{enumerate}
\item[\textup{(i)}] Every regular $k$-graph $H$ on $n$ vertices with $\delta_{k-1}(H)\ge(1-\eta)n$ has a decomposition into wreaths.
\item[\textup{(ii)}] Every collection of at most $\eta n/(2k)$ pairwise edge-disjoint wreaths in $\K$ can be extended to a decomposition of $\K$ into wreaths.
\end{enumerate}
\end{corollary}


Two constructions show the limits of these results. The first shows that the linear bound in Theorem~\ref{thm-list}(ii) is best possible up to a constant factor.

\begin{proposition}\label{prop-sharp}
For every $k\ge3$, there are infinitely many admissible $n$ for which $\K$ contains $(k-1)(n-k)$ pairwise edge-disjoint factors with all cycles of length $k!+1$ such that no decomposition of $\K$ into factors contains all of them.
\end{proposition}

The second construction concerns the minimum codegree. By a theorem of R\"odl, Ruci\'nski and Szemer\'edi~\cite{RRS}, for every fixed $\gamma>0$ and all sufficiently large $n$, a minimum codegree of $(1/2+\gamma)n$ guarantees a tight Hamilton cycle. It is natural to ask whether it also suffices for the decompositions considered here. When $k$ divides $n$, wreaths are perfect matchings, and Cheng, Glock and Lane~\cite{CGL} showed that the answer is positive. This confirms a conjecture from~\cite{GKO} and strengthens Corollary~\ref{cor-wreath}(i) in this case. Cheng, Glock and Lane~\cite{CGL} also conjectured that the same codegree suffices for a tight Hamilton decomposition of every large $r$-regular $k$-graph with $k\mid r$. Theorem~\ref{thm-main} gives this conclusion when the minimum codegree is at least $(1-\eps)n$. For $k=3$, however, the bound $(1/2+\gamma)n$ is too low. The following proposition, a regular version of an obstruction from~\cite{PS}, provides a regular $3$-graph whose vertex degree is divisible by $3$ and whose minimum codegree is $2n/3-3$. For every fixed $0<\gamma<1/6$ and infinitely many $n$, this $3$-graph therefore satisfies the hypotheses of the conjecture of Cheng, Glock and Lane, but it has no decomposition into tight cycles, and in particular no tight Hamilton decomposition.

\begin{proposition}\label{prop-codegree}
Let $a\ge4$ be an integer which is not divisible by $3$, and let $n=3a$. Then there exists a regular $3$-graph $H$ on $n$ vertices with vertex degree $3a(a-1)-3$ and $\delta_2(H)=2n/3-3$ which has no decomposition into tight cycles.
\end{proposition}

We now outline the proof of Theorem~\ref{thm-main}. It follows the strategy used for graphs in~\cite{GJKKO,KMO,KS}, which we first describe in general. The approximate decompositions described earlier leave a small proportion of the edges uncovered, and we cannot control which edges these are. To overcome this, we first set aside a small part of the factors and reserve a small subgraph of the $k$-graph to be decomposed. We then find an approximate decomposition of the rest of the $k$-graph into the other factors. The reserved subgraph is chosen so that its union with the uncovered edges can be decomposed into the part that we set aside, whatever the uncovered edges are. This strategy is known as the absorption method, and variants of it underlie several other major results in decomposition theory (see~\cite{CKLOT,GKLO,Kee,KS2,MPS}). As in~\cite{KS}, our variant uses the theory of designs for this final decomposition.

Two main difficulties arise when this strategy is applied to tight cycle factors. First, the theory of designs, which is the main general tool for exact hypergraph decompositions (see~\cite{GKLO,Kee,KII,K}), produces only copies of hypergraphs of bounded size, while a factor spans all $n$ vertices and its cycles may be very long. For graphs, this obstacle was overcome in~\cite{KS} by encoding cycles of arbitrary length in a design with pieces of bounded size. For tight cycles, such an encoding is harder to find, since consecutive pieces must overlap in $k-1$ vertices rather than in one. Second, cycles of length $k+1$ can cause divisibility obstructions even when $n$ is admissible, as the example above shows.

In our application of this method to Theorem~\ref{thm-main}, the reserved subgraph is a random subgraph of $H$, and the part set aside consists of cycles from a positive proportion of the factors $F_1,\dots,F_M$. We pack everything else into the edges of $H$ outside the reserved subgraph, using a packing lemma (Lemma~\ref{lem-pack}). This leaves a small proportion of these edges uncovered. Finally, we embed the cycles that we set aside in such a way that every edge of the reserved subgraph and every uncovered edge is used exactly once. For this last step, we use a completion lemma (Lemma~\ref{lem-random}), which decomposes a suitable hypergraph into copies of finitely many hypergraphs of bounded size, called templates. We derive these two lemmas in Section~\ref{sec-tools}, the first from a theorem in~\cite{EJ} on approximate decompositions and the second from the theorem on decompositions of labelled complexes in~\cite{KII}.

To overcome the first difficulty, we must represent the cycles that we set aside by templates of bounded size. We distinguish two cases. In the first case, a positive proportion of the vertices, counted over all factors, lie on cycles of one fixed length $b\ge k+2$. We then set aside only cycles of length $b$ and use a tight cycle of length $b$ as the only template (Lemma~\ref{lem-frequent}). Otherwise, a positive proportion of the vertices lie on long cycles, for instance when every factor is a tight Hamilton cycle.

In the second case, treated in Lemma~\ref{lem-long}, we use templates to represent short segments of the long cycles. In each reserved factor, we first set aside some cycles of length $k+1$, if necessary, to be represented by separate templates. We place blocks of $k-1$ consecutive vertices along the remaining cycles, leaving gaps between successive blocks. Each gap is filled with a sequence of vertices, which we call a word. In a cycle with blocks, every edge meets exactly one word, since each block has $k-1$ vertices. In each such cycle, we choose the length of one word so that the cycle has the prescribed length. We embed these words and any remaining cycles without blocks greedily in advance. The templates supply the other words, which have one of two fixed lengths. Each word template represents a word and the edges that meet it, and records which two blocks the word joins. We choose the blocks so that this is determined by a bounded number of parameters (Stage~1 of Section~\ref{sec-long}).

The completion lemma has two main hypotheses. The first is an integrality condition, called the integer span condition, which is necessary for a decomposition. The second asks for weights on the copies of the templates under which every edge is covered with total weight close to one. We obtain both from one simple observation. Let $x$ and $y$ be two consecutive vertices of a tight path which has at least $k-1$ further vertices on each side of them. Exchanging $x$ and $y$ replaces two edges of the path by two other edges and leaves all other edges unchanged. We use such exchanges to verify the integer span condition (Lemma~\ref{lem-exchange}). To obtain the weights, we fill the gaps with random words. Some sets of $k$ vertices are then used as edges slightly more often than others in expectation. We remove this imbalance by making one of the two orders of certain pairs of consecutive vertices slightly more likely than the other (Lemma~\ref{lem-law}). Exchanges also explain the second difficulty. Since $\Cyc_{k+1}$ is complete, exchanging two of its vertices does not change its edges, so exchanges are useless on cycles of length $k+1$. This is why we need condition~\eqref{eq-density}, which guarantees that a positive proportion of the vertices lie on longer cycles.

The paper is organized as follows. Section~\ref{sec-prelim} introduces our notation and tools. In Section~\ref{sec-main}, we reduce Theorem~\ref{thm-main} to Lemmas~\ref{lem-frequent} and~\ref{lem-long}, which are proved in Sections~\ref{sec-frequent} and~\ref{sec-long}, respectively. In Section~\ref{sec-law}, we prove Lemma~\ref{lem-law}, which provides the weights required by the completion lemma in the proof of Lemma~\ref{lem-long}. In Section~\ref{sec-deduce}, we deduce Theorem~\ref{thm-list} and Corollary~\ref{cor-wreath} from Theorem~\ref{thm-main}, and in Section~\ref{sec-sharp}, we prove Propositions~\ref{prop-sharp} and~\ref{prop-codegree}. Section~\ref{sec-tools} contains the proofs of the packing and completion lemmas. We conclude with three open problems in Section~\ref{sec-conclusion}.

\section{Preliminaries}\label{sec-prelim}

We collect the tools for the proof of Theorem~\ref{thm-main}. The
packing lemma (Lemma~\ref{lem-pack}) leaves few uncovered edges at each
set of $k-1$ vertices. We use the completion lemma
(Lemma~\ref{lem-random}) to cover these edges together with the reserved
edges, provided that an integrality condition holds. We derive these lemmas in
Section~\ref{sec-tools} from theorems of Ehard and Joos~\cite{EJ}
and of Keevash~\cite{KII}, respectively. We use the exchange lemma
(Lemma~\ref{lem-exchange}) both to verify the integrality condition
and to construct the weights in Section~\ref{sec-law}. We also need
two probabilistic lemmas (Lemmas~\ref{lem-conc} and~\ref{lem-greedy}).

Throughout the paper, $k\ge3$ is a fixed integer. A set of size $j$ is
called a \emph{$j$-set}. We identify a $k$-graph $H$ with its set of
edges, and we write $V(H)$ for its vertex set and $e(H)$ for its number of edges. We write $\Delta_{k-1}(H)$ for the maximum of $d_H(S)$ over all $(k-1)$-sets $S$ of vertices. The \emph{complement} $\overline H$
of $H$ is the $k$-graph on $V(H)$ whose edges are the $k$-sets of
vertices that are not edges of $H$. If $H$ has $n$ vertices, then every
$(k-1)$-set of vertices lies in exactly $n-k+1$ sets of $k$ vertices,
so
\begin{equation}\label{eq-complement}
 \delta_{k-1}(H)+\Delta_{k-1}(\overline H)=n-k+1 .
\end{equation}
A \emph{window} of a sequence or of a cyclic order of distinct vertices
is a set of $k$ consecutive vertices. Thus, the edges of a tight cycle
are the windows of the corresponding cyclic order. We write
$(x)_a=x(x-1)\cdots(x-a+1)$, and, for a set $A$ and an element $a$, we write $A+a$ for $A\cup\{a\}$. A factor on $N$ vertices has $N$ edges,
and we let
\begin{equation}\label{eq-w}
 w_N=N\binom Nk^{-1},
\end{equation}
which is the proportion of the $k$-sets of vertices that are edges of
the factor. By~\eqref{eq-M0}, we have $w_n=1/M_0$.

All asymptotic notation refers to $n\to\infty$. A hypothesis such as
$\Delta_{k-1}(\overline H)=o(n)$ concerns a sequence of $k$-graphs $H$
whose numbers of vertices tend to infinity, and the conclusions of our statements are then asserted for all sufficiently large $n$. The
implicit constants may depend on $k$ and on all parameters that are
declared to be fixed, and we write $O_k$ when an implicit constant
depends only on $k$. An estimate which is stated for several objects
holds uniformly over these objects. An event holds \emph{with high
probability} if its probability is $1-o(1)$.

We shall need to pack several lists of factors simultaneously in
random subgraphs of dense $k$-graphs. The random subgraphs need not be independent of one another.

\begin{lemma}[Packing]\label{lem-pack}
Consider $O(\log^2n)$ triples $(G,\rho,\mathcal F)$ such that
\begin{enumerate}
\item[\textup{(i)}] $G$ is a $k$-graph on $N=\Theta(n)$ vertices with
$\Delta_{k-1}(\overline G)=o(n)$,
\item[\textup{(ii)}] $\mathcal F$ is a list of $m$ factors on $N$
vertices, and
\item[\textup{(iii)}] $\rho=(1+\xi)mw_N$ satisfies
$\rho=\Omega((\log n)^{-2})$ and $\rho\le1$, where $\xi=\xi(n)>0$ tends
to $0$ sufficiently slowly.
\end{enumerate}
For each triple, let $G_\rho$ be the random subgraph of $G$ in which
every edge of $G$ is retained independently with probability $\rho$,
where the random subgraphs of different triples need not be
independent. Then, with high probability, for every triple, there is a
packing of $\mathcal F$ in $G_\rho$ such that the set $L$ of edges of
$G_\rho$ outside the packing satisfies $\Delta_{k-1}(L)=o(\rho n)$.
\end{lemma}

Our second tool concerns decompositions of a coloured hypergraph into copies of finitely many templates. Informally, a template is a small coloured $k$-graph, a placement is a copy of it, and the host is the coloured $k$-graph that we want to decompose into such copies. We now describe this setting precisely. Consider a vertex set which is partitioned into a fixed number of \emph{classes}, each of size $\Theta(n)$, and a fixed finite set of \emph{colours}. A \emph{coloured edge} is a pair which consists of a $k$-set of vertices and a colour. A \emph{template} consists of a fixed finite set of \emph{positions}, each of which is assigned to one of the classes, and of a set of coloured $k$-sets of positions, in which every $k$-set of positions has at most one colour. We consider finitely many fixed templates, which may have different numbers of positions. A \emph{placement} of a template is an injective map from its positions to the vertices which maps every position into its class, and the edges of the placement are the images of the coloured $k$-sets of the template. A coloured edge is \emph{possible} if it is an edge of some placement. A \emph{host} is a set of possible edges, so that a $k$-set of vertices may have several colours in a host. A placement is \emph{allowed} if all its edges belong to the host. A \emph{decomposition} of the host into the templates is a set of allowed placements such that every edge of the host is an edge of exactly one of them. This notion differs from the decompositions of $k$-graphs defined in the Introduction. Here the edges are coloured, the placements must respect the classes, and each template may be used any number of times. The \emph{edge vector} of a placement or of the host is the indicator vector of its set of edges, indexed by the possible edges. We say that the host satisfies the \emph{integer span condition} if its edge vector is an integer linear combination of edge vectors of placements. Here, all placements may be used, whether they are allowed or not. This condition is necessary for the existence of a decomposition, since the edge vectors of the placements in a decomposition sum to the edge vector of the host.

In our applications, the host is random, and we use the following setting. Some of the colours are called \emph{auxiliary}, and the others are called \emph{main}. Roughly speaking, the edges of main colours represent the edges of the $k$-graph that we want to decompose, and the edges of auxiliary colours record constraints on the placements. The host edges of auxiliary colours are fixed. There is a set $V$ of $n$ vertices, which is a union of classes, and every possible edge of a main colour comes with a $k$-subset of $V$, to which it \emph{decodes}. The possible edges which decode to a given $k$-subset of $V$ are its \emph{encodings}, and every $k$-subset of $V$ has a bounded number of encodings. Independently for each $k$-subset of $V$, we select at most one of its encodings, where each encoding $f$ is selected with a given probability $\pi_f=\Omega(1)$. The \emph{random host} consists of the fixed edges of auxiliary colours and of all selected encodings. Finally, a \emph{line} is the set of possible edges which are obtained from a possible edge by varying one of its vertices within its class, while the colour and the other vertices are kept fixed. We use lines to measure how much a host differs from the random host.

One of the conditions of the lemma concerns extensions. Roughly speaking, it requires that a template can be placed one vertex at a time with many choices at each step. It is stated in terms of the following notions. Let $h$ be a positive integer, and consider one of the templates. We replace every position by $h$ \emph{clones}, each of which is assigned to the class of its position. A \emph{requirement} is a set of $k$ clones of distinct positions which form a coloured $k$-set of the template, together with the colour of this $k$-set. Suppose that some of the clones are placed one at a time, that is, they are mapped to distinct vertices of their classes. A requirement is \emph{completed} by the last of its clones that is placed, and it is then \emph{satisfied} if the images of its clones, together with its colour, form an edge of the host.

\begin{lemma}[Completion]\label{lem-random}
Consider finitely many fixed templates and a random host as above.
There is a constant $h$, which depends only on the templates, such that
the following holds. Suppose that
\begin{enumerate}
\item[\textup{(i)}] whenever clones of the positions of a template are
placed one at a time, there are $\Omega(n)$ vertices for each clone,
in its class and distinct from the vertices used before, for which all
requirements of auxiliary colours that the clone completes are
satisfied, however the earlier clones have been placed,
\item[\textup{(ii)}] for every template and every injective placement
of clones of its positions, distinct requirements of main colours
decode to distinct $k$-subsets of $V$, and
\item[\textup{(iii)}] every placement $\phi$ all of whose edges of
auxiliary colours belong to the host has a weight
$w_\phi=\Theta(n^{k-q})$, where $q$ is the number of positions of its
template, such that the weights of these placements which contain $f$
sum to $1+o(1)$ for every host edge $f$ of an auxiliary colour, and to
$\pi_f+o(1)$ for every possible edge $f$ of a main colour.
\end{enumerate}
Then, with high probability, the following holds for every host which
is obtained from the random host by changing $o(n)$ edges on every
line, where only possible edges of main colours are added. If this host
satisfies the integer span condition, then it has a decomposition into
the templates.
\end{lemma}

We next prepare the verification of the integer span condition. Let
$\mathcal E$ be the free abelian group on the set of possible edges,
whose elements we regard as integer vectors indexed by the possible
edges, and let $\mathcal L$ be the subgroup of $\mathcal E$ which is
generated by the edge vectors of all placements. For
$x,y\in\mathcal E$, we write $x\equiv y$ if $x-y\in\mathcal L$. Thus,
the integer span condition states that the edge vector of the host is
congruent to $0$. In our applications, there is a main colour $P$ such
that the possible edges of colour $P$ are precisely the edges of this
colour on the $k$-subsets of $V$, each of which decodes to its $k$-set.
For a $k$-subset $e$ of $V$, we write $\chi(e)$ for the coordinate
vector of the edge of colour $P$ on $e$.

Let $a$ and $b$ be distinct vertices in $V$, and let $A$ and $B$ be
$(k-1)$-subsets of $V\setminus\{a,b\}$. The \emph{swap} of the
quadruple $(A,a,b,B)$ is
\begin{equation}\label{eq-swap}
 Q(A,a,b,B)=\chi(A+a)+\chi(B+b)-\chi(A+b)-\chi(B+a),
\end{equation}
and $|A\cap B|$ is its \emph{overlap}. The swap of $(A,b,a,B)$ is
$-Q(A,a,b,B)$, so the negative of a swap is a swap with the same
overlap. Swaps arise when two consecutive vertices are exchanged.
Consider a sequence or a cyclic order of distinct vertices of $V$ in
which $a$ is immediately followed by $b$, and suppose that $A$ is the
set of the $k-1$ vertices before $a$ and that $B$ is the set of the
$k-1$ vertices after $b$. A window which contains both $a$ and $b$ or
neither of them is the same set after $a$ and $b$ are exchanged. The
only other windows are $A+a$ and $B+b$, which become $A+b$ and $B+a$.
Hence,
\begin{equation}\label{eq-exchange}
 \text{the sum of $\chi(e)$ over all windows $e$ decreases by
 $Q(A,a,b,B)$ when $a$ and $b$ are exchanged.}
\end{equation}

\begin{lemma}[Exchange]\label{lem-exchange}
Let $n\ge2k+1$ and $0\le r\le k-2$. Then there are elements $c$ and
$d_v$ of $\mathcal E$, where $v$ ranges over $V$, and a sequence
$\mathcal S_e$ of quadruples for every $k$-subset $e$ of $V$ such that
the following hold.
\begin{enumerate}
\item[\textup{(i)}] Every $k$-subset $e$ of $V$ satisfies
\begin{equation}\label{eq-replace}
 \chi(e)=c+\sum_{v\in e}d_v+\sum_{(A,a,b,B)\in\mathcal S_e}Q(A,a,b,B),
\end{equation}
and all swaps in~\eqref{eq-replace} have overlap $r$.
\item[\textup{(ii)}] Every sequence $\mathcal S_e$ has at most
$4k(k-1)$ members, and it has at most $4k$ members if $r=0$ and
$n\ge3k-2$.
\item[\textup{(iii)}] The sequences $\mathcal S_e$ are determined by a
linear order of $V$, and a permutation of $V$ which is applied to the
linear order and to $e$ transforms the members of $\mathcal S_e$
accordingly.
\item[\textup{(iv)}] Suppose that $Q\equiv0$ for every swap $Q$ of
overlap $r$. Let $E_1$ and $E_2$ be finite families of $k$-subsets of
$V$ such that every vertex of $V$ lies in equally many members of $E_1$
and of $E_2$. Then the sum of $\chi(e)$ over the members $e$ of $E_1$
is congruent to the corresponding sum for $E_2$.
\end{enumerate}
\end{lemma}

\begin{proof}
For distinct $a,b\in V$ and a $(k-1)$-subset $A$ of
$V\setminus\{a,b\}$, let $\partial_{a,b}(A)=\chi(A+a)-\chi(A+b)$.
By~\eqref{eq-swap},
\begin{equation}\label{eq-partial}
 Q(A,a,b,B)=\partial_{a,b}(A)-\partial_{a,b}(B) .
\end{equation}
We first show that, for all $(k-1)$-subsets $A$ and $A'$ of
$V\setminus\{a,b\}$, the difference $\partial_{a,b}(A)-\partial_{a,b}(A')$ is a sum of at most $2(k-1)$
swaps of overlap $r$. We pass from $A$ to $A'$ through a sequence of at
most $k$ subsets of $V\setminus\{a,b\}$ of size $k-1$ in which consecutive members have exactly $k-2$ common elements. Let $B$ and
$B'$ be consecutive members. Since $n-(k+2)\ge k-1$, there is a
$(k-1)$-set $C$ which consists of $r$ elements of $B\cap B'$ and of
$k-1-r$ elements outside $B\cup B'\cup\{a,b\}$. Then
$|B\cap C|=|C\cap B'|=r$, and~\eqref{eq-partial} gives
\[
 \partial_{a,b}(B)-\partial_{a,b}(B')=Q(B,a,b,C)+Q(C,a,b,B') .
\]
Adding these identities along the sequence proves the claim. If $r=0$
and $n\ge3k-2$, then two swaps suffice. Indeed, if $A$ and $A'$ are
disjoint, then the difference is $Q(A,a,b,A')$. Otherwise,
$|A\cup A'|\le2k-3$, so there is a $(k-1)$-set $C$ which is disjoint
from $A\cup A'\cup\{a,b\}$, and the difference is
$Q(A,a,b,C)+Q(C,a,b,A')$.

We now define $c$ and $d_v$. Fix a vertex $o\in V$, and let $d_o=0$.
For every $a\ne o$, fix a $(k-1)$-subset $A_a$ of $V\setminus\{a,o\}$
and let $d_a=\partial_{a,o}(A_a)$. For a $k$-subset $e$ of $V$, let
$F(e)=\chi(e)-\sum_{v\in e}d_v$. Then every $(k-1)$-subset $A$ of
$V\setminus\{a,o\}$ satisfies
\[
 F(A+a)-F(A+o)=\partial_{a,o}(A)-\partial_{a,o}(A_a) .
\]
By the claim, this is a sum of at most $2(k-1)$ swaps of overlap $r$,
and so is its negative. We say that each of the sets $A+a$ and $A+o$ is
obtained from the other by a \emph{replacement}. Fix a $k$-subset $e_0$
of $V\setminus\{o\}$, and let $c=F(e_0)$. Every $k$-subset $e$ of $V$
can be transformed into $e_0$ by at most $2k$ replacements. If
$o\in e$, then we first replace $o$ by an element of $e_0\setminus e$.
After this, as long as the current set contains an element $x$ outside
$e_0$, we replace $x$ by $o$ and then $o$ by an element of $e_0$
outside the current set. Adding the differences of $F$ along these
replacements, we obtain $F(e)-c$ as a sum of at most $4k(k-1)$ swaps of
overlap $r$, and of at most $4k$ such swaps if $r=0$ and $n\ge3k-2$.
This proves \textup{(i)} and \textup{(ii)}.

For \textup{(iii)}, we make all choices in this construction with the
help of a linear order of $V$. Whenever a vertex or a set of vertices
with a given property is chosen, we take the vertices which come first in the linear order among those that qualify. This concerns $o$, the sets $A_a$, $e_0$ and $C$, the sequences from $A$ to $A'$ and the
elements involved in the replacements. The construction then commutes with the permutations of $V$.

For \textup{(iv)}, we add~\eqref{eq-replace} over the members of $E_1$
and subtract the sum over the members of $E_2$. The coefficient of
$d_v$ is the number of members of $E_1$ which contain $v$ minus the
corresponding number for $E_2$, which is $0$. The two families have the same number of members, since this number is $1/k$ times the sum of the numbers just considered, so the coefficient of $c$ is $0$ as well. The remaining terms are swaps of overlap $r$, which are congruent to $0$.
\end{proof}

The next lemma contains the concentration inequalities that we need. Its third part concerns random subsets, which are tested on prescribed elements.

\begin{lemma}[Concentration]\label{lem-conc}
Let $a$ be a fixed positive integer, let $\gamma>0$ be fixed, and let
$N\ge\log^2n$. Each of the following statements holds with probability
$1-n^{-\omega(1)}$.
\begin{enumerate}
\item[\textup{(i)}] Consider $N$ events, each of which is determined by
at most $a$ members of a family of independent random variables, such
that every variable is involved in at most $a$ of the events. Then the
number of events which occur differs from its expectation by at most
$N^{7/8}$.
\item[\textup{(ii)}] Let $x_1,\dots,x_N$ be independent random numbers,
each of which is uniformly distributed between $0$ and $1$. Then, for
every real number $y$ between $0$ and $1$, the number of indices $i$
with $x_i\le y$ differs from $yN$ by at most $2N^{7/8}$.
\item[\textup{(iii)}] Let $S_1,\dots,S_p$ be independent random sets,
where $p$ is bounded by a fixed power of $n$ and $S_i$ is a uniformly
random subset of size $d_i$ of a set $X_i$ with $|X_i|\ge\log^2n$ and
$\gamma|X_i|\le d_i\le(1-\gamma)|X_i|$. A \emph{cell} is a pair $(i,x)$
with $x\in X_i$. Consider $N$ \emph{tests}, each of which consists of
at most $a$ cells and either requires $x\in S_i$ for all its cells
$(i,x)$ or requires $x\notin S_i$ for all of them, such that every cell
belongs to at most $a$ tests. Then $\Omega(N)$ tests are passed.
\end{enumerate}
\end{lemma}

\begin{proof}
In \textup{(i)}, at most $aN$ variables are involved in the events, and
a change of the value of one variable changes the number of events
which occur by at most $a$. By the bounded differences inequality, this
number differs from its expectation by more than $N^{7/8}$ with
probability at most $2\exp(-2N^{3/4}/a^3)$, which is $n^{-\omega(1)}$,
since $N\ge\log^2n$.

For \textup{(ii)}, we apply \textup{(i)} to the events $x_i\le y$ for
each of the $N+1$ multiples $y$ of $1/N$ between $0$ and $1$. The above
bound shows that the probability that one of these applications fails
is still $n^{-\omega(1)}$. For every other $y$, the number in question
lies between the numbers for the two nearest multiples of $1/N$, which
differ from $yN$ by at most $N^{7/8}+1$.

For \textup{(iii)}, we generate the sets as follows. Every cell
receives a \emph{score}, which is a real number chosen uniformly at
random between $0$ and $1$, independently of all other cells, and $S_i$
consists of the $d_i$ elements $x$ of $X_i$ whose cells $(i,x)$ have
the lowest scores. By \textup{(ii)}, with probability
$1-n^{-\omega(1)}$, for every $i$, fewer than $d_i$ cells $(i,x)$ have
score at most $\gamma/2$, and more than $d_i$ such cells have score at
most $1-\gamma/2$. In this case, every cell with score at most
$\gamma/2$ satisfies $x\in S_i$, and every cell with score larger than
$1-\gamma/2$ satisfies $x\notin S_i$. A test is therefore passed if the
scores of all its cells are at most $\gamma/2$ or all larger than
$1-\gamma/2$, depending on its requirement. This has probability at
least $(\gamma/2)^a$ for each test, and \textup{(i)} applies to these
events.
\end{proof}

Our last tool concerns values which are chosen at random one at a time. It shows that events of small total likelihood rarely occur, even if the sets from which the values are chosen depend on the earlier choices.

\begin{lemma}[Random greedy choice]\label{lem-greedy}
Suppose that values are assigned to finitely many variables one at a
time, where the value of each variable is chosen uniformly at random
from a set of at least $n/3$ values, which may depend on the values
assigned before. An \emph{event} $E$ is a set of assignments of values
to a set of $d(E)\le k$ variables, and it \emph{occurs} if the values
of these variables form one of these assignments. Let $\mathcal T$ be a
family of events such that every variable is involved in at most $k$
events of $\mathcal T$ and
\begin{equation}\label{eq-weight}
 \sum_{E\in\mathcal T}|E|\Bigl(\frac3n\Bigr)^{d(E)}=o(n) .
\end{equation}
Then, with probability $1-n^{-\omega(1)}$, only $o(n)$ events of
$\mathcal T$ occur.
\end{lemma}

\begin{proof}
Let $W$ be the left-hand side of~\eqref{eq-weight}, and let
$t=\lceil\log^2n\rceil$. Any $d$ variables receive $d$ given values
with probability at most $(3/n)^d$, since each value is chosen from at
least $n/3$ values, whatever was chosen before. Hence, events
$E_1,\dots,E_t$ on pairwise disjoint sets of variables all occur with
probability at most the product of the numbers $|E_i|(3/n)^{d(E_i)}$,
and the expected number of sequences of $t$ events of $\mathcal T$ on
pairwise disjoint sets of variables which all occur is at most $W^t$.
On the other hand, suppose that at least $2W+k^2t$ events of
$\mathcal T$ occur, and choose such a sequence among them one event at
a time. Every event shares a variable with at most $k^2$ events of
$\mathcal T$, itself included, so more than $2W$ events are available
for each of the $t$ choices, and there are more than $(2W)^t$ such
sequences. If $W>0$, then, by Markov's inequality, this has probability at most $2^{-t}=n^{-\omega(1)}$, and, if $W=0$, then no event occurs. Since $2W+k^2t=o(n)$, the lemma follows.
\end{proof}

\section{Proof of Theorem~\ref{thm-main}}\label{sec-main}

We reduce Theorem~\ref{thm-main} to two lemmas. Throughout this
section and Sections~\ref{sec-frequent}--\ref{sec-law} we work in
the following setting. Let $M$ be a positive integer, let $H$ be a $kM$-regular $k$-graph on $n$ vertices with $\Delta_{k-1}(\overline H)=o(n)$, and let $F_1,\dots,F_M$ be factors on $n$ vertices. We write $V=V(H)$. The indices $1,\dots,M$ are called \emph{rows}. Since $H$ is $kM$-regular, we have $e(H)=Mn$. Every edge of $\overline H$ contains $k$ sets of $k-1$ vertices, so
$e(\overline H)\le\binom n{k-1}\Delta_{k-1}(\overline H)/k=o(n^k)$. By~\eqref{eq-M0}, this gives
\begin{equation}\label{eq-M}
 M=\frac{e(H)}n=(1-o(1))M_0 .
\end{equation}

\begin{lemma}\label{lem-frequent}
Let $b\ge k+2$ and $\eta>0$ be fixed. Suppose that there are at least
$\eta M$ rows $i$ such that $F_i$ has at least $\eta n$ vertices on
cycles of length $b$. Then $H$ has a decomposition into
$F_1,\dots,F_M$.
\end{lemma}

\begin{lemma}\label{lem-long}
Let $\eta>0$ be fixed. Suppose that there are at least $\eta M$ rows
$i$ such that $h(F_i)\ge\eta n$ and $F_i$ has $o(n)$ cycles of length
at least $k+2$. Then $H$ has a decomposition into $F_1,\dots,F_M$.
\end{lemma}

\begin{proof}[Proof of Theorem~\ref{thm-main}]
Suppose that the theorem fails for some $k\ge3$ and $0<\beta\le1$.
Then, for every positive integer $j$, there is a counterexample with
$\eps=1/j$ and $n\ge j$. By~\eqref{eq-complement}, these
counterexamples form a sequence with $n\to\infty$ and
$\Delta_{k-1}(\overline H)=o(n)$, so the above setting applies.
We distinguish two cases according to the cycle lengths of the
$nM$ vertices counted over the entire list.

Suppose first that there are a fixed integer $b\ge k+2$ and a
constant $\gamma>0$ such that, in infinitely many counterexamples,
at least $\gamma nM$ vertices lie on cycles of length $b$. In each
of these counterexamples, at least $\gamma M/2$ rows have at least
$\gamma n/2$ such vertices, since each row has only $n$ vertices.
Lemma~\ref{lem-frequent} with $\eta=\gamma/2$ gives a decomposition
for all sufficiently large members of this subsequence, a
contradiction.

Otherwise, for every fixed $b\ge k+2$, only $o(nM)$ vertices lie on
cycles of length $b$. We claim that the total number of cycles of
length at least $k+2$ is $o(nM)$. Indeed, for any fixed integer
$D\ge k+2$, there are $o(nM)$ such cycles of length at most $D$ and
at most $nM/D$ longer cycles. The claim follows since $D$ can be
taken arbitrarily large.

Write this total as $\alpha nM$, where $\alpha=o(1)$. By Markov's
inequality, at most $\beta M/4$ rows contain more than $4\alpha n/\beta$ cycles of
length at least $k+2$. On the other hand, by~\eqref{eq-density},
at least $\beta M/2$ rows satisfy $h(F_i)\ge\beta n/2$. Thus at least
$\beta M/4$ rows satisfy this bound and have at most
$4\alpha n/\beta=o(n)$ cycles of length at least $k+2$.
Lemma~\ref{lem-long} with $\eta=\beta/4$ again gives a contradiction.
\end{proof}

\section{Proof of Lemma~\ref{lem-frequent}}\label{sec-frequent}

Throughout this section, we assume the setting of
Section~\ref{sec-main} and the hypothesis of Lemma~\ref{lem-frequent}. In a positive proportion of the rows, we reserve some cycles of length $b$ and a random set of vertices on which to embed them. We describe a design whose placements represent the reserved cycles, then choose the host at random and pack all other cycles using Lemma~\ref{lem-pack}. Finally, we verify the integer span condition and apply Lemma~\ref{lem-random} to embed the reserved cycles in the remaining edges.

We begin with the choice of the rows and of the reserved sets. Let
$T=\lceil\log^2n\rceil$, and let $m$ be the largest multiple of $T$
such that $B=m^{k-1}$ satisfies $B\le\eta M/2$. Then $m=\Theta(n)$
by~\eqref{eq-M}. We choose $B$ rows $i$ such that $F_i$ has at least
$\eta n$ vertices on cycles of length $b$, and we index them by the
elements of $\Z_m^{k-1}$. From now on, a chosen row is identified with
its index $r=(r_1,\dots,r_{k-1})$. The \emph{label} $\ell(r)$ of a
chosen row $r$ is the residue of $r_1+\dots+r_{k-1}$ modulo $T$, which
is well defined, since $T$ divides $m$. If all coordinates of $r$ but
one are fixed, then every element of $\Z_T$ is the label for exactly
$m/T$ values of the remaining coordinate. In particular, every label is received by exactly $B/T$ chosen rows.

Let $u=b\lfloor\eta n/(2b)\rfloor$. In each chosen row $r$, we reserve
$u/b$ cycles of length $b$ of its factor, and we write $F'_r$ for the
factor on $n-u$ vertices which consists of the other cycles. For
$j\in\Z_T$, let $I_j$ be a uniformly random $u$-subset of $V$, where
these sets are independent, and let $V_j=V\setminus I_j$. We shall
embed the reserved cycles of row $r$ on $I(r)=I_{\ell(r)}$ and $F'_r$
on $V\setminus I(r)$. Rows with the same label share the same set,
so we can treat them in a single application of Lemma~\ref{lem-pack}.
For a $k$-subset $e$ of $V$, let $a_e$ be the number of labels $j$ with $e\subseteq I_j$, and let $a'_e$ be the number of labels $j$ with $e\subseteq V_j$.

The following properties hold with high probability. The first one
follows from Lemma~\ref{lem-conc}\textup{(i)} and the other two from Lemma~\ref{lem-conc}\textup{(iii)}, in each case together with a union bound over polynomially many choices.
\begin{enumerate}
\item[\textup{(R1)}] Every $k$-subset $e$ of $V$ satisfies
\[
 a_e=\binom uk\binom nk^{-1}T+o(T)\qquad\text{and}\qquad
 a'_e=\binom{n-u}k\binom nk^{-1}T+o(T) .
\]
\item[\textup{(R2)}] For any bounded number of labels, $\Omega(n)$
vertices lie in the sets $I_j$ of all these labels $j$.
\item[\textup{(R3)}] For any bounded number of pairs, each of which
consists of a vertex $v\in V$ and an element $d\in\Z_T$, there are
$\Omega(T)$ elements $x\in\Z_T$ such that $v\in I_{x+d}$ for all the
pairs $(v,d)$.
\end{enumerate} For (R2) and (R3), the cells are the pairs $(j,v)$ with $j\in\Z_T$ and $v\in V$, and the random sets are the sets $I_j$. In (R2), there is one test for each vertex $v$, which consists of the cells $(j,v)$ for the given labels $j$ and requires $v\in I_j$. In (R3), there is one test for each $x\in\Z_T$, which consists of the cells $(x+d,v)$ for the given pairs. In both cases, every cell belongs to a bounded number of tests. We fix sets $I_j$ with these three properties. By (R1)
and~\eqref{eq-w}, every $k$-subset $e$ of $V$ satisfies
\begin{equation}\label{eq-ae}
 \frac BT\,w_ua_e=\frac{Bu}{\binom nk}+o(1)\qquad\text{and}\qquad
 \frac BT\,w_{n-u}a'_e=\frac{B(n-u)}{\binom nk}+o(1),
\end{equation}
since $Bw_u=O(1)$ and $Bw_{n-u}=O(1)$. We write $W(e)$ for the first of
these two quantities. As $B=\Theta(M_0)$ and $u=\Theta(n)$, we have
$W(e)=\Omega(1)$.

We now describe the design. The classes are $V$ and $k-1$ \emph{row
classes}, each of which is a copy of $\Z_m$, so that a chosen row $r$
is a set of $k-1$ vertices, one in each row class. There are a main
colour $P$ and an auxiliary colour $X$. The single template has $b$
positions in $V$, whose windows in a fixed cyclic order have colour
$P$, and one position in each row class. Each position in $V$, together
with the $k-1$ positions in the row classes, forms a $k$-set of colour
$X$. The host has an edge of colour $X$ on $\{v\}\cup r$ for every
chosen row $r$ and every $v\in I(r)$. Every $k$-subset of $V$ has a
single encoding, namely the edge of colour $P$ on it. A placement whose edges of colour $X$ belong to the host thus describes a copy of
$\Cyc_b$ on vertices of $I(r)$ for a chosen row $r$.

We verify conditions \textup{(i)} and \textup{(ii)} of
Lemma~\ref{lem-random} and prepare condition \textup{(iii)}. For
\textup{(i)}, consider first a clone of a position in $V$. The
requirements of colour $X$ which it completes involve a bounded number of chosen rows, and they are satisfied by every vertex which lies in the sets $I_j$ of the labels $j$ of these rows. By (R2), there are $\Omega(n)$ such vertices. Consider now a clone of the position in one of the row classes. Each requirement of colour $X$ which it completes consists of a vertex $v\in V$ and of elements of the other row classes, and an element $x$ of the row class satisfies it if and only if $v\in I_{x+d}$, where $d$ is the residue of the sum of these elements modulo $T$ and $x$ is reduced modulo $T$. By (R3), this holds for all these requirements for $\Omega(T)$ residues of $x$, each of which
belongs to $m/T$ elements of the row class. In both cases, only a
bounded number of the $\Omega(n)$ vertices found have been used before. Condition \textup{(ii)} holds, since distinct windows of injectively placed clones are distinct subsets of $V$. For \textup{(iii)}, every placement whose edges of colour $X$ belong to the host receives the weight $u/(b(u)_b)$. This is the expected number of reserved cycles of its row $r$ which are mapped to it when the $u/b$ reserved cycles are embedded in $I(r)$ by a uniformly random bijection, and it is of the
required order $n^{1-b}$, as the template has $b+k-1$ positions. An
edge of colour $X$ lies in $b(u-1)_{b-1}$ such placements, so the
weights of the placements which contain it sum to $1$. Now let $e$ be a
$k$-subset of $V$, and let $r$ be a chosen row with $e\subseteq I(r)$.
The edge of colour $P$ on $e$ lies in $b\,k!\,(u-k)_{b-k}$ such
placements with row $r$, whose weights sum to $u\,k!/(u)_k=w_u$. There are $(B/T)a_e$ such rows $r$. Hence, the weights of all placements which contain the edge of colour $P$ on $e$ sum to $W(e)$, and condition \textup{(iii)} requires that this edge is selected with probability $W(e)+o(1)$.

We next choose the host at random and pack all the cycles that are not reserved. Let $V_*=V$ and $B_*=M-B$, and let $B_j=B/T$ for $j\in\Z_T$, so that the index $*$ stands for the rows that are not chosen. Independently for each $k$-subset $e$ of $V$, we assign $e$ to at most one index $j\in\Z_T\cup\{*\}$ with $e\subseteq V_j$, where each such
index is taken with probability
\begin{equation}\label{eq-pj}
 p_j=(1+\xi)B_jw_{|V_j|},
\end{equation}
and $\xi$ tends to $0$ so slowly that Lemma~\ref{lem-pack} applies
below. Let $R$ be the set of $k$-subsets of $V$ which are assigned to
no index. By~\eqref{eq-ae}, \eqref{eq-w} and~\eqref{eq-M}, the
probabilities of the indices $j$ with $e\subseteq V_j$ sum to
\[
 (1+\xi)\Bigl(B_*w_n+\frac BT\,w_{n-u}a'_e\Bigr)
 =(1+\xi)\Bigl(\frac M{M_0}-\frac{Bu}{\binom nk}+o(1)\Bigr)
 =1-W(e)+o(1) .
\]
Since $W(e)=\Omega(1)$, this sum is less than $1$ when $n$ is large,
so the random assignment is well defined, and
\begin{equation}\label{eq-piR}
 \text{$e$ belongs to $R$ with probability $W(e)+o(1)$.}
\end{equation}
In the random host, the edges of colour $P$ are those on the members of $R$. Thus, condition \textup{(iii)} of Lemma~\ref{lem-random} holds by~\eqref{eq-piR}, and the lemma applies to this random host.

For every index $j$, the edges of $H$ which are assigned to $j$ form a
random subgraph of the subgraph of $H$ induced by $V_j$, in which every edge is retained with probability $p_j$. We pack the factors of the rows that are not chosen in this random subgraph for $j=*$, and, for $j\in\Z_T$, we pack the factors $F'_r$ of the chosen rows $r$ with
label $j$ in the random subgraph for $j$. In each case, we pack $B_j$
factors on $|V_j|$ vertices, in accordance with~\eqref{eq-pj}.
Moreover, $p_*=\Theta(1)$ and $p_j=\Theta(1/T)$ for $j\in\Z_T$, and the
complement of the subgraph of $H$ induced by $V_j$ has maximum codegree $o(n)$. Hence, Lemma~\ref{lem-pack} applies to these $T+1$ packings.
With high probability, all of them exist, and the set $L$ of edges of
$H$ which are assigned to an index and lie outside its packing
satisfies
\[
 \Delta_{k-1}(L)=o(n)\Bigl(p_*+\sum_{j\in\Z_T}p_j\Bigr)=o(n) .
\]
We fix an outcome of the random assignment for which these packings exist and for which the conclusion of Lemma~\ref{lem-random} holds. The host is obtained from the random host by deleting the edges of colour $P$ on $k$-sets outside $H$ and adding those on the members of $L$. This changes $o(n)$ edges on every line, since $\Delta_{k-1}(\overline H)=o(n)$ and $\Delta_{k-1}(L)=o(n)$. The edges of colour $P$ of the host are now those on the members of $(R\cap H)\cup L$, which are precisely the edges of $H$ outside the
packings.

It remains to verify the integer span condition. In every chosen row
$r$, we partition $I(r)$ arbitrarily into sets of size $b$, and we
place the template on each of them. The sum of the edge vectors of
these placements is congruent to $0$, and it agrees with the edge
vector of the host in colour $X$. Let $E_1$ be the family of the
windows of these placements, and let $E_2=(R\cap H)\cup L$. In colour $P$, the two vectors are the sums of $\chi(e)$ over the members $e$ of $E_1$ and of $E_2$, respectively. Every vertex lies in equally many
members of $E_1$ and of $E_2$. Indeed, add the edges of the packings to
both families. Then $E_2$ becomes the set of edges of $H$, which is
$kM$-regular, and $E_1$ becomes the family of the windows of $M$
factors on $V$, one for each row, each of which is $k$-regular. By
Lemma~\ref{lem-exchange}\textup{(iv)}, it therefore suffices to show that $Q\equiv0$ for every swap $Q$ of overlap $r_0=\max\{0,2k-b\}$. Here, $r_0\le k-2$, since $b\ge k+2$.

Consider a placement of the template and two vertices $x$ and $y$ which are consecutive in its cyclic order. If $x$ and $y$ are exchanged, then the edges of colour $X$ do not change. By~\eqref{eq-exchange}, the edge vectors of the two placements therefore differ by the swap $Q(A,x,y,A')$, where $A$ is the set of the $k-1$ vertices before $x$ and $A'$ is the set of the $k-1$ vertices after $y$, and so this swap is congruent to $0$. The sets $A'$ and $A$ consist of the first and of the last $k-1$ vertices of the sequence of $b-2$ vertices which remains when $x$ and $y$ are removed from the cyclic order, so
$|A\cap A'|=\max\{0,2(k-1)-(b-2)\}=r_0$. Conversely, every swap of overlap $r_0$ arises in this way, since all placements may be used, whether they are allowed or not. Indeed, given $x$, $y$, $A$ and $A'$, we arrange along this sequence the vertices of $A'\setminus A$, then
those of $A\cap A'$ or, if this set is empty, $b-2k$ further vertices,
and then the vertices of $A\setminus A'$. Hence, the host satisfies the
integer span condition.

Lemma~\ref{lem-random} now yields a decomposition of the host into the template. By the edges of colour $X$, the placements with a given row $r$ are copies of $\Cyc_b$ on pairwise disjoint subsets of $I(r)$ whose union is $I(r)$. They serve as the $u/b$ reserved cycles of row $r$, and, together with the copy of $F'_r$ on $V\setminus I(r)$, they form a
copy of the factor of row $r$. By the edges of colour $P$, these copies
use every member of $(R\cap H)\cup L$ exactly once. Together with the
packings found above, this is a decomposition of $H$ into
$F_1,\dots,F_M$, which proves Lemma~\ref{lem-frequent}.

\section{Proof of Lemma~\ref{lem-long}}\label{sec-long}

We assume the setting of Section~\ref{sec-main} and the hypothesis
of Lemma~\ref{lem-long}. It suffices to show that every subsequence
has a further subsequence along which the required decomposition
exists for all sufficiently large $n$. Indeed, if the lemma failed
infinitely often, a subsequence of counterexamples would have no such further subsequence. We start with an arbitrary subsequence.

We follow the strategy of Section~\ref{sec-frequent}, but, as outlined in the introduction, the long cycles are now built from blocks and words. Only the words represented by templates need to have bounded length.

The proof has seven stages. In Stage~1, we reserve a positive
proportion of the rows and equip each
reserved row with a cyclic order of blocks which is determined by a bounded number of parameters. In Stage~2, we distribute the blocks among the cycles of the row and choose the lengths of the words. In Stage~3, we describe the design whose templates represent the words. In Stage~4, we fill the reserved rows at random, which provides the weights for Lemma~\ref{lem-random}. In Stage~5, we choose the roles of the vertices of $H$ in this construction and embed a small number of exceptional pieces one vertex at a time. In Stage~6, we reduce the integer span condition to a count of edges. In Stage~7, we choose the host at random, pack the rows that are not reserved and complete the proof.

\medskip\noindent\textbf{Stage 1.} By hypothesis, there is a set
of at least $\eta M$ rows $i$ such that $h(F_i)\ge\eta n$ and $F_i$
has $o(n)$ cycles of length at least $k+2$.
For each such row $i$, let $a_i$ be the number of cycles of length
$k+1$ in $F_i$. Pass to a further subsequence along which a median of
the ratios $a_i/n$ converges to a limit $\lambda$. If $\lambda>0$,
let $\delta=\lambda/2$, retain the rows with $a_i\ge\delta n$ and
put $s_i=a_i$ in these rows. If $\lambda=0$, retain the rows at or
below the median and put $s_i=0$ in these rows. In either case, for
all sufficiently large $n$ we have at least $\eta M/2$
\emph{retained} rows, and $a_i-s_i=o(n)$ uniformly over them.

In each retained row $i$ we set aside $s_i$ cycles of length $k+1$
for the design. The distinction between the two cases ensures that
either $s_i=0$ for every retained row or $s_i\ge\delta n$ for every
retained row, as required for the weights in Stage~7. The other
cycles of $F_i$ are the
\emph{remaining cycles} of row $i$. By the hypothesis on cycles of
length at least $k+2$ and the bound on $a_i-s_i$, their number
$\nu_i$ is $o(n)$. They have
\begin{equation}\label{eq-hi}
 h_i=n-(k+1)s_i\ge\eta n
\end{equation}
vertices in total, since $h_i$ is either $h(F_i)$ or $n$.

The construction below involves a partition of the vertex set and
bijections between its parts. We describe it on an abstract set of $n$
vertices, which we also denote by $V$, and we postpone to Stage~5 the
choice of the bijection between this set and $V(H)$. Let $J$ be an
integer which is sufficiently large in terms of $k$ and $\eta$, and let
$m$ be the largest power of two with $m\le n/(2J)$, so that
$m>n/(4J)$. We partition $V$ into $J$ \emph{anchor classes} of size
$m$, each of which is identified with $\Z_m$, and a set $U$ of at least
$n/2$ vertices. The element of $\Z_m$ which corresponds to a vertex of
an anchor class is the \emph{label} of this vertex. A \emph{pool} is a
sequence $g=(A_1,\dots,A_{k-1})$ of $k-1$ distinct anchor classes, and
its \emph{interior} is $I_g=V\setminus(A_1\cup\dots\cup A_{k-1})$,
which has
\[
 s=n-(k-1)m
\]
vertices. Let $G=(J)_{k-1}$ be the number of pools. A given vertex lies
in the interiors of all but a proportion of at most $(k-1)/J$ of the
pools, so every set of at most $2k$ vertices is contained in the
interiors of all but a proportion $O_k(1/J)$ of the pools.

Every pool receives the same number of rows. More precisely, for each
pool, we consider the indices
\begin{equation}\label{eq-grid}
 r=(b_1,\dots,b_{k-2},c)\in
 \mathcal B_1\times\dots\times\mathcal B_{k-2}\times\{1,\dots,C\},
\end{equation}
where $\mathcal B_1$ is the set of the odd elements of $\Z_m$, each of
$\mathcal B_2,\dots,\mathcal B_{k-2}$ is the set of the even elements
of $\Z_m$, and $C$ is the largest integer such that the total number
$B=G(m/2)^{k-2}C$ of pairs $(g,r)$ is at most half the number of
retained rows. Thus, $B\le M/2$.
By~\eqref{eq-M}, we have $C=\Theta(n)$ and $B=\Omega(M_0)$. We choose
$B$ retained rows and assign them bijectively to the pairs $(g,r)$.
These rows are called \emph{reserved}, and a reserved row is identified
with its pair $(g,r)$. The coordinate $c$ only distinguishes the rows
which agree in the pool and in $b_1,\dots,b_{k-2}$.

We now define the blocks. Consider a reserved row $(g,r)$ with
$g=(A_1,\dots,A_{k-1})$ and $r$ as in~\eqref{eq-grid}. For
$1\le a\le k-2$ and every $x\in\Z_m$, we join the vertex of $A_a$ with
label $x$ to the vertex of $A_{a+1}$ with label $x+b_a$. This yields
$m$ vertex-disjoint sequences of $k-1$ vertices, each of which begins
in $A_1$ and ends in $A_{k-1}$. These sequences are the \emph{blocks}
of the row, and their vertices are its \emph{anchors}. For every
$z\in\Z_m$, the \emph{gap} $z$ leads from the block which ends at the
vertex of $A_{k-1}$ with label $z$ to the block which begins at the
vertex of $A_1$ with label $z$. The latter block ends at the label
$z+b_1+\dots+b_{k-2}$, so it is followed by the gap with this label.
The sum $b_1+\dots+b_{k-2}$ is odd by the choice of the sets
$\mathcal B_a$, and $m$ is a power of two, so this sum generates
$\Z_m$. Hence, the blocks and the gaps alternate along a single cyclic
order which contains all $m$ blocks. For example, if $k=3$ and $x_z$
and $y_z$ denote the vertices of $A_1$ and $A_2$ with label $z$, then
the gap $z$ leads from the block $x_{z-b_1}y_z$ to the block
$x_zy_{z+b_1}$.

Every gap will be filled by a \emph{word}, that is, a sequence of at
least $k$ distinct vertices of $I_g$, which are called its
\emph{letters}. All vertices of row $(g,r)$ other than its anchors will
be chosen in $I_g$. Consider a word in a gap. Since the word has at
least $k$ letters and a block has $k-1$ anchors, a window which
contains a letter of the word contains anchors of at most one block and
no letter of another word. Such a window is \emph{internal} if it
contains no anchor. Otherwise, it is a \emph{boundary window}. It has
type $L_j$ if it consists of the last $j$ anchors of the block before
the gap and the first $k-j$ letters of the word, and type $R_j$ if it
consists of the last $k-j$ letters of the word and the first $j$
anchors of the block after the gap, where $1\le j\le k-1$. The anchors
of a boundary window at the gap $z$ are determined by the coordinates
\begin{equation}\label{eq-decode}
 D_{L_j}=(z,b_{k-j},\dots,b_{k-2})\qquad\text{and}\qquad
 D_{R_j}=(z,b_1,\dots,b_{j-1}),
\end{equation}
respectively. Indeed, the last $j$ anchors before the gap lie in
$A_{k-1},A_{k-2},\dots,A_{k-j}$ and have the labels $z$, $z-b_{k-2}$,
$z-b_{k-2}-b_{k-3}$ and so on, and the first $j$ anchors after the gap
lie in $A_1,\dots,A_j$ and have the labels $z$, $z+b_1$, $z+b_1+b_2$
and so on. Conversely, the anchors determine the coordinates
in~\eqref{eq-decode}, since $z$ is the label of the anchor nearest to
the gap and every $b_a$ is the difference of the labels of two
consecutive anchors. Thus, for a fixed pool and a fixed
type,~\eqref{eq-decode} is a bijection between the tuples of
coordinates and the tuples of anchors which arise.

A \emph{slot} consists of a pool, a type $L_j$ or $R_j$ and a tuple of
coordinates as in~\eqref{eq-decode}, and we say that the slot has $j$
anchors. A slot with $j$ anchors occurs in exactly
$C(m/2)^{k-1-j}=\Theta(n^{k-j})$ reserved rows, once in each of them,
since it prescribes $j-1$ of the coordinates in~\eqref{eq-grid} and $z$
labels one gap of each row.

\medskip\noindent\textbf{Stage 2.} We distribute the blocks of each
reserved row among its remaining cycles and choose the lengths of the
words. Initially, every word has $2k$ or $5J$ letters. We may later
lengthen one word in each cycle that receives a block. A word with $2k$ letters is long enough
for an exchange of two consecutive letters which have $k-1$ letters on
each side, and $5J$ exceeds the average number of letters that the
gaps must receive. A \emph{unit} consists of a block and the word in
the gap after it, so a unit initially has $\ell_1=3k-1$ or $\ell_2=5J+k-1$
vertices.

Consider a reserved row $i$. To ensure that all $m$ units fit in the
$\nu_i$ remaining cycles, we take the number $d_i$ of words with $5J$
letters to be the largest integer such that
\begin{equation}\label{eq-ni}
 n_i=m\ell_1+d_i(\ell_2-\ell_1)\qquad\text{satisfies}\qquad
 n_i\le h_i-\ell_2\nu_i .
\end{equation}
Thus, $n_i$ is the number of vertices of $d_i$ units with $\ell_2$
vertices and $m-d_i$ units with $\ell_1$ vertices. By~\eqref{eq-hi} and
the bounds on $m$, we have
$2J\eta-o(1)\le(h_i-\ell_2\nu_i)/m\le4J$. For large $J$, the lower
bound exceeds $\ell_1$ and the upper bound is smaller than $\ell_2$, in
both cases by a positive constant. Hence, $d_i$ is well defined, and
there is a fixed $\gamma>0$ such that
\begin{equation}\label{eq-di}
 \gamma m\le d_i\le(1-\gamma)m
\end{equation}
for all reserved rows. By the choice of $d_i$ in~\eqref{eq-ni},
\begin{equation}\label{eq-lengths}
 \ell_2\nu_i\le h_i-n_i<\ell_2\nu_i+\ell_2-\ell_1=o(n) .
\end{equation}

We choose a set of $d_i$ gaps of row $i$ and one block of row $i$
uniformly at random, independently of each other and of the choices in
the other rows. The words in the chosen gaps have $5J$ letters, the
other words have $2k$ letters, and we write $t_i(z)$ for the number of
letters chosen for the gap $z$. Beginning with the chosen block, we go
through the units in their cyclic order and distribute them among the
remaining cycles in a fixed order. Each cycle in turn receives the
longest initial segment of the remaining sequence of units that fits
within the cycle. This segment may be empty. All $m$ units are
distributed in this way. Indeed, if any unit were left over, each
cycle would have fewer than $\ell_2$ unused vertices, since the next
unit did not fit. The units already distributed would then have more than
$h_i-\ell_2\nu_i\ge n_i$ vertices in total, which is impossible.

Consider a cycle which receives a nonempty sequence of units. The gap
of its last unit is called \emph{marked}. We redirect this gap so that
it ends at the first block of the sequence, and we add to its word as
many letters as the cycle has vertices outside its units. The blocks
and words of the sequence then form a tight cycle of the required
length. Before the redirection, the marked gap ended at the first block
of the next nonempty sequence. Hence, the marked gaps of a row end at
the same blocks as before, possibly in a different order. The words in the
marked gaps and the remaining cycles without units are the
\emph{exceptional pieces} of row $i$. By~\eqref{eq-lengths}, they have
at most $5J\nu_i+h_i-n_i=o(n)$ vertices in total.

The random choices have two properties which we need later. To state
them, we call a pair which consists of a reserved row $i$ and a gap $z$
a \emph{cell}. For a fixed pool, a cell is given by the $k$ coordinates
$b_1,\dots,b_{k-2},c,z$, and a \emph{line of cells} consists of the
cells of the pool which agree in all but one of these coordinates.
Similarly, a \emph{line of rows} consists of the reserved rows of a
pool which agree in all but one of the coordinates
in~\eqref{eq-grid}. The following holds with high probability.
\begin{enumerate}
\item[\textup{(M1)}] Every line of cells contains only $o(n)$ cells
whose gap is marked.
\item[\textup{(M2)}] Let $t\in\{2k,5J\}$, and consider a bounded number
of lines of cells of the same pool along which the same coordinate
varies. Then there are $\Omega(n)$ values of this coordinate for which
the corresponding cell $(i,z)$ of each of these lines satisfies
$t_i(z)=t$ and has a gap that is not marked.
\end{enumerate}
For (M1), a line along which $z$ varies lies in a single row, which has
at most $\nu_i=o(n)$ marked gaps. On every other line, the cells lie in
distinct rows, whose choices are independent. In each row, every gap is
marked with the same probability. Indeed, a rotation of the cyclic
order of the units, applied to the chosen block and to the chosen set
of gaps, preserves their joint distribution and rotates the marked
gaps. As a row has at most $\nu_i$ marked gaps, this probability is at
most $\nu_i/m=o(1)$, and (M1) follows from
Lemma~\ref{lem-conc}\textup{(i)}, since there are polynomially many
lines. For (M2), we apply Lemma~\ref{lem-conc}\textup{(iii)} to the
chosen sets of gaps, which is possible by~\eqref{eq-di}. Each value of
the varying coordinate gives a test, which consists of the
corresponding cells of the given lines and requires that all their gaps
are chosen if $t=5J$, and that none of them is chosen if $t=2k$.
Distinct values give disjoint sets of cells. Hence, $\Omega(n)$ tests
are passed, and, by (M1), only $o(n)$ of them involve a marked gap. We
fix choices for which (M1) and (M2) hold.

For a slot $\sigma$, let $m_\sigma$ be the number of reserved rows in
which $\sigma$ occurs and its gap is not marked. The cells in which a
slot with $j$ anchors occurs form $(m/2)^{k-1-j}$ lines along which $c$
varies, so (M1) gives
\begin{equation}\label{eq-msigma}
 m_\sigma=C(m/2)^{k-1-j}-o(n^{k-j})=\Theta(n^{k-j}) .
\end{equation}

\medskip\noindent\textbf{Stage 3.} We describe the design to which we
shall apply Lemma~\ref{lem-random}. Its classes are the $J$ anchor
classes and $U$, which we call \emph{physical} classes, and $k$ further
classes, namely the sets $\mathcal B_1,\dots,\mathcal B_{k-2}$ for the
coordinates $b_1,\dots,b_{k-2}$, the set $\{1,\dots,C\}$ for the
coordinate $c$ and a copy of $\Z_m$ for $z$. All classes have size
$\Theta(n)$, and the $k$ further classes are the same for all pools.
The colours are a main colour $P$ and, for each pool, auxiliary colours
$S_{2k}$, $S_{5J}$ and $X$ and main colours $L_j$ and $R_j$ for
$1\le j\le k-1$. We do not indicate the pool in the notation. For each
pool $g$, each $t\in\{2k,5J\}$ and each sequence of $t$ physical
classes contained in $I_g$, there is a \emph{word template}. Its
positions are $z$, the positions $b_1,\dots,b_{k-2},c$, which form the
set $r$, and $v_1,\dots,v_t$, where $v_i$ is assigned to the $i$th
class of the sequence. Its coloured $k$-sets are listed in
Table~\ref{tab-edges}, in which $D_{L_j}$ and $D_{R_j}$ denote the sets
of positions given by~\eqref{eq-decode}. A placement of a word template
thus describes a word $v_1\cdots v_t$ in the gap $z$ of the row
$(g,r)$, and every such word is described by a placement of exactly one
word template, since its letters determine the sequence of classes. The
edges of colours $P$, $L_j$ and $R_j$ of the placement describe the
$t+k-1$ windows which contain a letter of the word, where a boundary
window with $j$ anchors is represented by $j$ coordinates and $k-j$
letters.

\begin{table}[ht]
\centering
\begin{tabular}{@{}lll@{}}
\toprule
Colour & Positions & Range\\
\midrule
$S_t$ & $\{z\}\cup r$ & once\\
$X$ & $\{v_i\}\cup r$ & $1\le i\le t$\\
$P$ & $\{v_i,\dots,v_{i+k-1}\}$ & $1\le i\le t-k+1$\\
$L_j$ & $D_{L_j}\cup\{v_1,\dots,v_{k-j}\}$ & $1\le j\le k-1$\\
$R_j$ & $D_{R_j}\cup\{v_{t-k+j+1},\dots,v_t\}$ & $1\le j\le k-1$\\
\bottomrule
\end{tabular}
\caption{The coloured $k$-sets of a word template with positions $z$,
$r$ and $v_1,\dots,v_t$, where $t=2k$ or $t=5J$.}\label{tab-edges}
\end{table}

If $s_i\ge\delta n$ in the retained rows, then, for each pool $g$ and
each sequence of $k+1$ physical classes contained in $I_g$, there is,
in addition, a \emph{simplex template}. Its positions are those of the
set $r$ and $v_1,\dots,v_{k+1}$. The $k$-sets $\{v_i\}\cup r$ have
colour $X$ for $1\le i\le k+1$, and all $k$-subsets of
$\{v_1,\dots,v_{k+1}\}$ have colour $P$. A placement of a simplex
template thus describes a cycle of length $k+1$ of the row $(g,r)$.

The edges of auxiliary colours of the host are as follows. For every
reserved row $i=(g,r)$, there is an edge of colour $S_{t_i(z)}$ on
$\{z\}\cup r$ for every gap $z$ which is not marked, and an edge of
colour $X$ on $\{v\}\cup r$ for every $v\in I_g$. Some of the edges of
colour $X$ will be deleted in Stage~7. In a decomposition of the host
which remains after these deletions, the edges of colours $S_{2k}$ and
$S_{5J}$ ensure that every gap which is not marked receives exactly one
word of the chosen length, and the edges of colour $X$ ensure that the
words and the cycles of length $k+1$ of a row are vertex-disjoint and
contain all the vertices of $I_g$ that are still available.

We next describe the encodings. Every $k$-subset $e$ of $V$ has an
\emph{internal encoding}, namely the edge of colour $P$ on $e$, which
does not depend on the pool. Moreover, $e$ has a \emph{boundary
encoding} for every slot whose anchors belong to $e$ and whose pool
contains the other vertices of $e$ in its interior. It is the edge of
colour $L_j$ or $R_j$ on the coordinates of the slot and the other
vertices of $e$, and we call it an encoding \emph{at} this slot. By the
bijection~\eqref{eq-decode}, every $k$-subset of $V$ has at most one
boundary encoding for each pool and each type, and so it has a bounded
number of encodings.

Conditions \textup{(i)} and \textup{(ii)} of Lemma~\ref{lem-random}
can be verified at this point. For \textup{(i)}, the requirements of
colours $S_{2k}$ and $S_{5J}$ which a clone completes belong to a
single template, so they concern the same $t$, and they correspond to
a bounded number of cells which vary along lines in the coordinate of
the clone. Hence, they are covered by (M2). A requirement of colour $X$
is always satisfied, since the positions $v_i$ are assigned to classes
contained in $I_g$ and the host has an edge of colour $X$ on
$\{v\}\cup r$ for every $v\in I_g$ and every row $(g,r)$. For
\textup{(ii)}, consider an injective placement of clones of the
positions of a template and two distinct requirements of main colours.
If they have the same colour, then they decode to distinct $k$-sets by
the bijection~\eqref{eq-decode} and the injectivity of the placement.
Requirements with different numbers of anchors decode to distinct
$k$-sets, and so do a requirement of colour $L_j$ and a requirement of
colour $R_j$ with $j<k-1$, whose anchors lie in different classes.
Finally, a requirement of colour $L_{k-1}$ contains a clone of $v_1$,
and a requirement of colour $R_{k-1}$ contains a clone of $v_t$. These
two clones are placed on distinct vertices, which are the only vertices
of the two decoded $k$-sets in $I_g$, so these $k$-sets are distinct.

\medskip\noindent\textbf{Stage 4.} We fill the reserved rows at random,
which provides the weights for condition \textup{(iii)} of
Lemma~\ref{lem-random}. Consider a reserved row $i=(g,r)$. By Stages~1
and~2, its anchors occupy $(k-1)m$ of the $n$ vertices of $F_i$, and
the other $s$ vertices of $F_i$ are the letters of the words, the
vertices of the remaining cycles without units and the vertices of the
$s_i$ cycles of length $k+1$ set aside in Stage~1. In the \emph{uniform
filling}, these $s$ vertices are mapped to $I_g$ by a uniformly random
bijection, independently for all reserved rows. Every reserved row is
then a copy of its factor on $V$, and it has exactly $n$ windows. A
window is \emph{exceptional} if it contains a vertex of an exceptional
piece. The filling determines a placement of a word template for every
gap which is not marked, namely the placement which describes its word,
and a placement of a simplex template for each of the $s_i$ cycles of
length $k+1$, whose vertices we consider in a fixed order. The windows
which are not exceptional are precisely the windows described by the
edges of main colours of these placements. The \emph{mass} $\mu_f$ of
an encoding $f$ is the expected number of these placements, in all
reserved rows, which contain $f$.

Under the uniform filling, the expected number of occurrences of a
$k$-subset of $V$ as a window may depend on the subset. To correct
this imbalance, we divide the first $2k\lfloor t/(2k)\rfloor$ letters
of every word of length $t$ in an unmarked gap into \emph{segments}
of $2k$ consecutive letters.
The \emph{middle letters} of a segment are its $k$th letter and its
$(k+1)$st letter. To obtain a \emph{biased filling}, we first choose
a uniform filling. Given this filling, we resample the order of the
two middle letters independently in each segment, with probabilities
depending only on the two possible sequences of letters in that
segment. All positions outside the middle pairs retain their joint
distribution.
In particular, the exceptional windows and the boundary windows are
unchanged, since none contains a middle letter.

\begin{lemma}\label{lem-law}
There is a biased filling with the following properties.
\begin{enumerate}
\item[\textup{(i)}] For every $k$-subset $e$ of $V$, the expected
number of windows of the reserved rows which are equal to $e$ is
$B/M_0$. The exceptional windows contribute $o(1)$ to this number, and
the boundary windows contribute at most $B/(4M_0)$.
\item[\textup{(ii)}] Every encoding $f$ satisfies $\mu_f=\Omega(1)$.
\item[\textup{(iii)}] For every gap $z$ of a reserved row $i=(g,r)$
which is not marked, every sequence of $t_i(z)$ distinct vertices of $I_g$ is
the word in this gap with probability $\Theta(n^{-t_i(z)})$.
\end{enumerate}
\end{lemma}

We prove Lemma~\ref{lem-law} in Section~\ref{sec-law}, where we use
only the constructions of Stages~1 to~3. From now on, we fix a biased
filling as in the lemma and call it the \emph{trial}. Two consequences
of its definition will be used below. Let $f$ be an encoding at a slot
$\sigma$ with $j$ anchors and pool $g$. The boundary window at $\sigma$
of each of the $m_\sigma$ words concerned contains $k-j$ letters, which
form a uniformly random $(k-j)$-subset of $I_g$, and so
\begin{equation}\label{eq-muf}
 \mu_f=m_\sigma\binom s{k-j}^{-1}.
\end{equation}
In particular, the encodings at $\sigma$ have total mass $m_\sigma$.
Moreover, for every $k$-subset $e$ of $V$, the masses of the encodings
of $e$ sum to the expected number of windows equal to $e$ which are not
exceptional, and this is $B/M_0-o(1)$ by
Lemma~\ref{lem-law}\textup{(i)}.

\medskip\noindent\textbf{Stage 5.} We identify the vertex set of the
construction with $V(H)$, and we embed the exceptional pieces. Both
tasks are applications of Lemma~\ref{lem-greedy}. Their purpose is to
ensure that two families of $k$-sets are sparse on every line of the
design, namely the $k$-sets outside $H$ and the edges used by the
exceptional pieces. To make this precise, a \emph{decoded line} is the
family of $k$-subsets of $V$ to which the edges of a line of a main
colour decode.

We first describe the decoded lines. The members of a decoded line
have a common part, which we call its \emph{core}, and their other
parts are nonempty and pairwise disjoint. This is clear if the vertex
which varies along the line lies in a physical class. If $z$ varies,
then the label of every anchor is $z$ plus a constant, so the other
parts consist of all the anchors. If one of the coordinates $b_a$
in~\eqref{eq-decode} varies, then the label of every anchor is either
constant or equal to $b_a$ or $-b_a$ plus a constant, and the latter
holds for at least one anchor. The other parts consist of the anchors
of this kind.

We now choose the bijection between $V$ and $V(H)$. We map the
vertices of the anchor classes one at a time, each to a uniformly
random unused vertex of $H$. The anchor classes contain at most
$n/2$ vertices in total, so at least $n/2$ choices are available at
each step. Thus Lemma~\ref{lem-greedy} applies with the vertices of
the anchor classes as variables. Consider a decoded
line along which $z$ or one of the coordinates $b_a$ varies, and an
injective map from its core to $V(H)$. For each member of the line, we
consider the event that its other part, together with the image of the
core, is mapped to a $k$-set outside $H$. An event on $d$ variables
consists of at most $n^{d-1}\Delta_{k-1}(\overline H)$ assignments,
since the last of the $d$ values completes a $(k-1)$-set to a $k$-set
outside $H$. Thus, it contributes $O_k(\Delta_{k-1}(\overline H)/n)$
to~\eqref{eq-weight}, which is $o(1)$. A line has $O(n)$ members, and
their events concern pairwise disjoint sets of variables,
so~\eqref{eq-weight} holds for the family of these events. There are
polynomially many such families. Hence, with high probability, only
$o(n)$ events occur in each family, and we fix a map with this
property. We extend it by an arbitrary bijection from $U$ to the other
vertices of $H$. From now on, we identify $V$ with $V(H)$. A
decoded line along which a vertex of a physical class varies has at
most $\Delta_{k-1}(\overline H)$ members outside $H$, and, for every
other decoded line, we apply the above to the map which agrees with the
bijection on its core. Therefore,
\begin{equation}\label{eq-sparseH}
 \text{every decoded line has only $o(n)$ members outside $H$.}
\end{equation}

We next embed the exceptional pieces. The variables are now the
vertices of the exceptional pieces of all reserved rows, in a fixed
order. A variable of a row with pool $g$ takes its values in $I_g$. A
value is \emph{available} if it has not been used in the same row and
if every window which it completes is an edge of $H$ that has not been
used by an exceptional window before. The value of each variable is
chosen uniformly at random among the available values if there are at
least $n/3$ of them, and among all vertices of $I_g$ which have not
been used in the same row otherwise. In the second case, the values
are chosen from at least $s-o(n)\ge n/3$ vertices, so
Lemma~\ref{lem-greedy} applies. We consider two kinds of families of
events.

The families of the first kind control the exceptional windows. For
every decoded line $\mathcal A$, there is a family which contains one
event for each exceptional window, namely that this window is mapped to
a member of $\mathcal A$. Every variable lies in at most $k$ windows.
Consider an exceptional window with $d$ variables. Its
other vertices are anchors, and its variables receive distinct values
in $I_g$. In the trial, these $d$ vertices form a uniformly random
sequence of $d$ distinct vertices of $I_g$. Hence, the number of
assignments in the event is $(s)_d$ times the probability that the
window is a member of $\mathcal A$ in the trial, and its contribution
to~\eqref{eq-weight} is at most $3^k$ times this probability.
By Lemma~\ref{lem-law}\textup{(i)}, the expected number of exceptional
windows which are members of $\mathcal A$ in the trial is $o(n)$, since
$\mathcal A$ has $O(n)$ members. Thus,~\eqref{eq-weight} holds.

The families of the second kind control the vertices. For every vertex
$v$ and every line of rows, there is a family which contains one event
for each variable of a row of the line, namely that $v$ is the value of
this variable. These rows have $o(n^2)$ variables in total, and each
event contributes $3/n$, so~\eqref{eq-weight} holds again.

There are polynomially many families. Hence, with high probability,
every decoded line contains only $o(n)$ edges used by exceptional
windows, and every vertex is used by the exceptional pieces of only
$o(n)$ rows of every line of rows. We fix an outcome with these two
properties, and we check that the second case in the choice of the
values never occurred. By~\eqref{eq-sparseH}, a decoded line has $o(n)$
members outside $H$. The $k$-sets which contain a given $(k-1)$-set
are contained in $J+1$ decoded lines, one for each physical class.
Hence, when a variable is assigned, each of the at most $k$ windows
which it completes excludes only $o(n)$ values. Moreover, only $o(n)$
vertices of $I_g$ have been used in the same row. Thus, at least
$s-o(n)>n/3$ values are available at all times. Windows which are
completed at the same time are distinct, since the vertices of a row
are distinct. Therefore, the exceptional windows are mapped to distinct
edges of $H$. Let $E_*$ be the set of these edges, and let
$H'=H\setminus E_*$. By the above,
\begin{equation}\label{eq-sparse}
 \text{every decoded line has only $o(n)$ members outside $H'$.}
\end{equation}
\medskip\noindent\textbf{Stage 6.} We reduce the integer span condition
to a count of edges at the slots. Suppose that the factors of the rows
that are not reserved are packed in $H'$, and let $E$ be the set of
edges of $H'$ outside this packing. Consider a host with the following
edges. Its edges of auxiliary colours are those described in Stage~3,
except for the edge of colour $X$ on $\{v\}\cup r$ for every reserved
row $(g,r)$ and every vertex $v$ used by its exceptional pieces. Its
edges of main colours are encodings of the members of $E$, exactly one
for each member. We show that
\begin{equation}\label{eq-claim}
\parbox{0.86\textwidth}{such a host satisfies the integer span
condition if, for every slot $\sigma$, exactly $m_\sigma$ of its edges
are encodings at $\sigma$.}
\end{equation}
The condition on the slots is also necessary for a decomposition of
the host. Indeed, the host has an edge of colour $S_{2k}$ or $S_{5J}$
for exactly $m_\sigma$ of the cells in which $\sigma$ occurs, and the
word in each of these cells has exactly one boundary window at
$\sigma$.

To prove~\eqref{eq-claim}, we compare the host with a sum of
placements. For a reserved row $i=(g,r)$, let $W_i$ be the set of
vertices of $I_g$ which are not used by the exceptional pieces of row
$i$. Then
\begin{equation}\label{eq-Wi}
 |W_i|=\sum_zt_i(z)+(k+1)s_i,
\end{equation}
where the sum is over the gaps $z$ of row $i$ which are not marked.
Indeed, $F_i$ has $n$ vertices, of which $(k-1)m$ are anchors, and
$I_g$ has $n-(k-1)m$ vertices. In every reserved row $i$, we distribute
the vertices of $W_i$ arbitrarily among words of length $t_i(z)$ in the
gaps $z$ which are not marked and $s_i$ sequences of length $k+1$, and
we consider the corresponding placements of word templates and simplex
templates. The sum of their edge vectors is congruent to $0$, and it
agrees with the edge vector of the host at the edges of auxiliary
colours. Let $E'$ be the family of the windows which the edges of main
colours of these placements describe. For a possible edge $f$, we write
$\chi_f$ for its coordinate vector. We shall prove the following two
statements.
\begin{enumerate}
\item[\textup{(S1)}] Every swap $Q$ of overlap $0$ satisfies
$Q\equiv0$.
\item[\textup{(S2)}] For every slot $\sigma$, there is an element
$c_\sigma$ of $\mathcal E$ such that $\chi_f\equiv\chi(e)+c_\sigma$ for
every $k$-subset $e$ of $V$ with an encoding $f$ at $\sigma$.
\end{enumerate}
These statements imply~\eqref{eq-claim}. Indeed, exactly $m_\sigma$
members of $E'$ are boundary windows at $\sigma$, one for each cell in
which $\sigma$ occurs and whose gap is not marked. If the host has
exactly $m_\sigma$ encodings at $\sigma$ as well, then, by (S2), its
edge vector and the sum of the edge vectors of the placements are
congruent to the sum of $\chi(e)$ over the members $e$ of $E$ and of
$E'$, respectively, up to the same edges of auxiliary colours and the
same multiple of each $c_\sigma$. Every vertex lies in equally many
members of $E$ and of $E'$. To see this, add the members of $E_*$ and
the edges of the packing to both families. Then $E$ becomes the set of
edges of $H$, which is $kM$-regular, and $E'$ becomes the family of the
windows of $M$ factors on $V$. By (S1) and
Lemma~\ref{lem-exchange}\textup{(iv)} with $r=0$, the two sums are
congruent, so the edge vector of the host is congruent to $0$.

For (S1), consider a placement of a word template with $t=2k$. If the
letters $v_k$ and $v_{k+1}$ are exchanged, then exactly two edges of
the placement change, namely the two internal windows which contain
exactly one of these letters. By~\eqref{eq-exchange}, the edge vectors
of the two placements differ by the swap $Q(A,v_k,v_{k+1},A')$, where
$A=\{v_1,\dots,v_{k-1}\}$ and $A'=\{v_{k+2},\dots,v_{2k}\}$, and so
this swap is congruent to $0$. Since any $2k$ vertices lie in $I_g$ for
some pool $g$ and all sequences of classes occur among the templates,
this gives (S1).

For (S2), let $\sigma$ be a slot of type $L_j$ with pool $g$, and let
$A_\sigma$ be the set of its anchors. For a set $Y'$ of $k-j$ vertices
of $I_g$, we write $f(Y')$ for the encoding of $A_\sigma\cup Y'$ at
$\sigma$. Consider a placement of a word template in a row and a gap in
which $\sigma$ occurs. Let $x$ and $y$ be the letters in positions
$k-j$ and $k-j+1$ of the word, let $Y$ be the set of the first $k-j-1$
letters, and let $A'$ be the set of the $k-1$ letters after $y$, which
exist, since the word has at least $2k$ letters. If $x$ and $y$ are
exchanged, then exactly two edges of the placement change, namely the
boundary window of type $L_j$, which ends at $x$, and the internal
window which begins at $y$. Comparing the two placements, we obtain
\begin{equation}\label{eq-slotswap}
 \chi_{f(Y+x)}-\chi_{f(Y+y)}\equiv\chi(A'+x)-\chi(A'+y)
 \equiv\chi(A_\sigma\cup Y+x)-\chi(A_\sigma\cup Y+y),
\end{equation}
where the second congruence is (S1) for the swap
$Q(A_\sigma\cup Y,x,y,A')$. Here, $Y$ may be any set of $k-j-1$
vertices of $I_g$, and $x$ and $y$ may be any two vertices of $I_g$
outside $Y$. Thus, by~\eqref{eq-slotswap}, the residue of
$\chi_{f(Y')}-\chi(A_\sigma\cup Y')$ modulo $\mathcal L$ does not
change when one element of the $(k-j)$-set $Y'$ is replaced by another
vertex of $I_g$, and so it is the same for all $(k-j)$-subsets $Y'$ of
$I_g$. This proves (S2) for slots of type $L_j$, and the same argument
applies to slots of type $R_j$ by symmetry.

\medskip\noindent\textbf{Stage 7.} By Stage~6, we need exactly
$m_\sigma$ encodings at each slot $\sigma$, while
Lemma~\ref{lem-random} requires independent selections. We first
choose a random host in which these counts are correct in expectation.
After packing the rows that are not reserved, we adjust the counts using the
$o(n)$ changes per line allowed by Lemma~\ref{lem-random}.

The random host is defined as follows. Let
\begin{equation}\label{eq-p}
 p=1-(1+\xi)\frac{M-B}{M_0}=\frac B{M_0}+o(1),
\end{equation}
where $\xi$ tends to $0$ so slowly that Lemma~\ref{lem-pack} applies
below, and the estimate follows from~\eqref{eq-M}. For a $k$-subset $e$
of $V$, let $\mu_e$ be the mass of its internal encoding, and let $b_e$
be the total mass of its boundary encodings. By
Lemma~\ref{lem-law}\textup{(i)} and the remarks after the lemma,
\begin{equation}\label{eq-masses}
 \mu_e+b_e=\frac B{M_0}-o(1)\qquad\text{and}\qquad
 b_e\le\frac B{4M_0} .
\end{equation}
Independently for each $k$-subset $e$ of $V$, we make one of the
following choices. With probability $1-p$, we assign $e$ to the
packing. With probability $2\mu_f$, for each boundary encoding $f$ of
$e$, we include $e$ in a set $R$ and let $e$ \emph{nominate} $f$. With
the remaining probability $p-2b_e$, we include $e$ in $R$ without a
nomination. This is possible by~\eqref{eq-p} and~\eqref{eq-masses}.
Moreover, $e$ receives a \emph{priority}, which is a real number chosen
uniformly at random between $0$ and $1$, independently of all other
choices. If $e\in R$ has nominated an encoding and its priority is at
most $1/2$, then the nominated encoding is selected. For every other
$e\in R$, the internal encoding is selected. Thus, a boundary encoding
$f$ is selected with probability $\mu_f$, and,
by~\eqref{eq-p} and~\eqref{eq-masses}, the internal encoding of $e$ is
selected with probability $p-b_e=\mu_e+o(1)$. All these probabilities
are $\Omega(1)$ by Lemma~\ref{lem-law}\textup{(ii)}.

We now verify condition \textup{(iii)} of Lemma~\ref{lem-random}. A
placement of a word template in the gap $z$ of a reserved row $i$ whose
edges of auxiliary colours belong to the host receives as weight the
probability that its word is the word in this gap in the trial. A
placement of a simplex template in row $i=(g,r)$ receives the weight
$s_i/(s)_{k+1}$, which is the expected number of the $s_i$ cycles of
length $k+1$ whose vertices form its sequence in the trial. A word
template has $q=t+k$ positions, a simplex template has $q=2k$
positions, and $s_i=\Theta(n)$ whenever simplex templates are used.
Hence, all weights are $\Theta(n^{k-q})$ by
Lemma~\ref{lem-law}\textup{(iii)}. The weights of the placements which
contain a given edge of colour $S_{2k}$ or $S_{5J}$ sum to $1$. The
weights of the placements which contain the edge of colour $X$ on
$\{v\}\cup r$ sum to the probability that $v$ is not a vertex of an
exceptional piece of the row $(g,r)$ in the trial, which is $1-o(1)$.
The weights of the placements which contain an encoding $f$ sum to
$\mu_f$, which differs by $o(1)$ from the probability that $f$ is
selected. Conditions \textup{(i)} and \textup{(ii)} were verified in
Stage~3. Hence, Lemma~\ref{lem-random} applies to the random host.

We now change the random host in three ways, each of which changes only
$o(n)$ edges on every line. First, we delete the edge of colour $X$ on
$\{v\}\cup r$ for every reserved row $(g,r)$ and every vertex $v$ used
by its exceptional pieces, and we delete all selected encodings which
decode to $k$-sets outside $H'$. On a line of colour $X$ along which
a coordinate of the row varies, the first deletion concerns $o(n)$
edges by the choice of the outcome in Stage~5. On a line of colour $X$
along which the vertex varies, it concerns $o(n)$ edges, since the
exceptional pieces of a row have $o(n)$ vertices. The second deletion
concerns $o(n)$ edges on every line by~\eqref{eq-sparse}.

Secondly, we pack the rows that are not reserved. The edges of $H'$
which are assigned to the packing form a random subgraph of $H'$ in
which every edge is retained with probability $1-p$,
and~\eqref{eq-sparse} for the lines of colour $P$ gives
$\Delta_{k-1}(\overline{H'})=o(n)$. By~\eqref{eq-p} and~\eqref{eq-w},
we have $1-p=(1+\xi)(M-B)w_n$, and this is bounded away from $0$, since
$B\le M/2$ and $M=(1-o(1))M_0$. Hence, with high probability, Lemma~\ref{lem-pack} yields a
packing of the $M-B$ factors of these rows in this random subgraph such
that the set $L$ of its edges outside the packing satisfies
$\Delta_{k-1}(L)=o(n)$. We add the internal encodings of the members of
$L$ to the host.

Thirdly, we adjust the number of edges at every slot. Let $\sigma$ be a
slot with $j$ anchors and pool $g$. The $k$-sets which have an encoding
at $\sigma$ are the unions of the set of anchors of $\sigma$ with the
$(k-j)$-subsets of $I_g$. Each of them nominates its encoding at
$\sigma$ independently, and, by~\eqref{eq-muf}, the expected number of
these nominations is $2m_\sigma$. By
Lemma~\ref{lem-conc}\textup{(i)} and~\eqref{eq-msigma}, their number is
$(2+o(1))m_\sigma$ with probability $1-n^{-\omega(1)}$. The same
estimate holds for the number of nominations by members of $H'$, since
the $k$-sets in question are contained in $O(n^{k-j-1})$ decoded lines
along which a letter varies, and~\eqref{eq-sparse} applies to each of
them. At each slot $\sigma$, we select the $m_\sigma$ nominations of
lowest priority among those made by members of $R\cap H'$ at $\sigma$.
Different slots concern disjoint sets of members of $R$, since each
member nominates at most one encoding. We select the internal encoding
of each member of $R\cap H'$ for which no boundary encoding has been
selected. Given
the nominations, the priorities are independent and uniformly
distributed, so, by Lemma~\ref{lem-conc}\textup{(ii)}, the largest
priority of a selected nomination is $1/2+o(1)$ at every slot. Thus,
the selection differs from that of the random host only for $k$-sets
whose priority differs from $1/2$ by $o(1)$. By
Lemma~\ref{lem-conc}\textup{(ii)} again, with high probability, every
decoded line contains only $o(n)$ such $k$-sets. This includes the
lines of colour $P$, since the priority is attached to the $k$-set and
not to its encodings.

We fix random choices for which all the above holds. After the three
changes, the edges of main colours of the host are encodings of the
members of $(R\cap H')\cup L$, exactly one for each member, and exactly
$m_\sigma$ of them are encodings at $\sigma$, for every slot $\sigma$.
The members of $(R\cap H')\cup L$ are the edges of $H'$ outside the
packing. Hence, the host satisfies the integer span condition
by~\eqref{eq-claim}, and Lemma~\ref{lem-random} yields a decomposition
of the host into the templates.

It remains to read off the factors. Consider a reserved row $i=(g,r)$.
By the edges of colours $S_{2k}$ and $S_{5J}$, the decomposition has
exactly one placement of a word template in each gap $z$ of row $i$
which is not marked, and its word has length $t_i(z)$. By the edges of
colour $X$, the words and the sequences given by the placements of
simplex templates with row $i$ are vertex-disjoint, and their vertices
are precisely those of the set $W_i$ of Stage~6. By~\eqref{eq-Wi},
there are exactly $s_i$ such sequences. We insert the words into their
gaps. By~\eqref{eq-decode}, the edges of colours $L_j$ and $R_j$ of a
placement decode to the boundary windows of its word. Hence, the
windows of the words and of the $s_i$ cycles of length $k+1$, over all
reserved rows, are exactly the members of $(R\cap H')\cup L$, each of
which occurs once. Together with the exceptional pieces of row $i$, these
placements form a copy of $F_i$ as described in Stage~2. Combining
these copies with the packing of the rows that are not reserved gives
a decomposition of $H$ into
$F_1,\dots,F_M$, which proves Lemma~\ref{lem-long}.

\section{Proof of Lemma~\ref{lem-law}}\label{sec-law}

We keep the notation of Section~\ref{sec-long}. We first show that
under the uniform filling all $k$-subsets of $V$ occur as windows
almost equally often in expectation. We then use
Lemma~\ref{lem-exchange} to express the deviation from exact balance
as a linear combination of swaps of overlap $0$ with small
coefficients. Finally, we choose the probabilities of the biased
filling so that exchanges of middle letters realise these swaps.

The reserved rows have $Bn$ windows in total. For a $k$-subset $e$ of
$V$, let $\mu_0(e)$ be the expected number of these windows equal to
$e$ in the uniform filling, divided by $Bn$, and let
\begin{equation}\label{eq-D}
 D(e)=\binom nk^{-1}-\mu_0(e) .
\end{equation}
We claim that every vertex $v\in V$ and every $k$-subset $e$ of $V$
satisfy
\begin{equation}\label{eq-balanced}
 \sum_{e'\ni v}D(e')=0\qquad\text{and}\qquad
 |D(e)|=O_k\Bigl(\frac1{Jn^k}\Bigr),
\end{equation}
where the sum is over the $k$-subsets $e'$ of $V$ which contain $v$.
For the first part, note that every vertex lies in exactly $k$ windows
of every reserved row, so the numbers $\mu_0(e')$ in this sum add up to
$k/n$. The same holds for the numbers $\binom nk^{-1}$, since $v$ lies
in a proportion $k/n$ of the $k$-subsets of $V$.

For the second part of~\eqref{eq-balanced}, we first consider the
windows without anchors. A row with pool $g$ has $2(k-1)m$ windows with
anchors, since every gap has $k-1$ boundary windows at each of its two
ends, and each of its other $n-2(k-1)m$ windows is a uniformly random
$k$-subset of $I_g$. All pools have the same number of rows, and all
but a proportion $O_k(1/J)$ of the pools contain $e$ in their
interiors. Hence, the windows without anchors contribute
\[
 \Bigl(1-O_k\Bigl(\frac1J\Bigr)\Bigr)\Bigl(1-\frac{2(k-1)m}n\Bigr)
 \binom sk^{-1}
\]
to $\mu_0(e)$. This differs from $\binom nk^{-1}$ by $O_k(1/(Jn^k))$,
since $m\le n/(2J)$ and $s=n-(k-1)m$.

It remains to bound the contribution of the windows with anchors.
Consider one of the $2(k-1)$ types, with $j$ anchors, and a window
which is chosen uniformly at random among the windows of this type in
all reserved rows. These windows are a proportion $m/n$ of all windows.
The pool of the random window is uniformly distributed, so its $j$
anchor classes form a uniformly random sequence of $j$ distinct anchor
classes. If the window is equal to $e$, then each of these classes
contains exactly one vertex of $e$, which has probability
$O_k(J^{-j})$. Given the pool, the anchors of the window correspond
under~\eqref{eq-decode} to a tuple of coordinates which is uniformly
distributed over $m(m/2)^{j-1}$ tuples. Here, the redirection of the
marked gaps plays no role, since the marked gaps of a row end at the
same blocks as before, in a different order. Finally, the $k-j$ letters
of the window form a uniformly random subset of $I_g$, so they are the
other vertices of $e$ with probability at most $\binom s{k-j}^{-1}$.
Hence, the windows of this type contribute at most
\[
 \frac mn\cdot O_k(J^{-j})\cdot\frac{2^{j-1}}{m^j}\cdot
 \binom s{k-j}^{-1}=O_k\Bigl(\frac1{Jn^k}\Bigr)
\]
to $\mu_0(e)$, where we use $m>n/(4J)$ and $s\ge n/2$. This
proves~\eqref{eq-balanced}.

We next express the deviation in terms of swaps. We apply
Lemma~\ref{lem-exchange} with $r=0$ in the design of
Section~\ref{sec-long}, and we allow real coefficients. We
multiply~\eqref{eq-replace} by $D(e)$ and add over all $k$-subsets $e$
of $V$. This gives
\begin{equation}\label{eq-Dswaps}
 \sum_eD(e)\chi(e)=\sum_eD(e)\sum_{(A,a,b,A')\in\mathcal S_e}Q(A,a,b,A').
\end{equation}
Indeed, the coefficient of $d_v$ is $0$ by~\eqref{eq-balanced}, and the
coefficient of $c$ is the sum of all the numbers $D(e)$, which is $0$
by~\eqref{eq-D}, since the numbers $\mu_0(e)$ add up to $1$.

The right-hand side of~\eqref{eq-Dswaps} depends on the linear order of
$V$ which determines the sequences $\mathcal S_e$, and we average it
over all linear orders. To prepare for this, we write the swaps in
terms of sequences. For a sequence $T=(x_1,\dots,x_{2k})$ of distinct
vertices of $V$, let
\[
 C(T)=\chi(\{x_1,\dots,x_k\})+\chi(\{x_{k+1},\dots,x_{2k}\}),
\]
and let $\tau T$ be the sequence which is obtained from $T$ by
exchanging $x_k$ and $x_{k+1}$. Let $(A,a,b,A')$ be a quadruple with
$A\cap A'=\emptyset$, and let $T$ be the sequence which consists of the
elements of $A$ in the linear order of $V$, then $a$ and $b$, and then
the elements of $A'$ in the linear order. By~\eqref{eq-swap}, we have
$Q(A,a,b,A')=C(T)-C(\tau T)$. We substitute this
in~\eqref{eq-Dswaps}. For a given linear order, the right-hand side
becomes a list of terms, each of which consists of a coefficient $D(e)$
or $-D(e)$ and a sequence, and every quadruple yields two terms with
opposite coefficients and with sequences $T$ and $\tau T$. Let
$\zeta'(T)$ be the sum of the coefficients of the terms with sequence
$T$, and let $a(T)$ be the number of these terms. Then
\begin{equation}\label{eq-order}
 \sum_eD(e)\chi(e)=\sum_T\zeta'(T)C(T),\qquad
 \zeta'(\tau T)=-\zeta'(T),\qquad
 |\zeta'(T)|\le a(T)\max_e|D(e)|,
\end{equation}
where the sum is over all sequences $T$ of $2k$ distinct vertices of
$V$. By Lemma~\ref{lem-exchange}\textup{(ii)}, the list has at most
$8k\binom nk$ terms. By Lemma~\ref{lem-exchange}\textup{(iii)}, a
permutation of $V$ which is applied to the linear order permutes the
sequences of the terms accordingly. Hence, for a uniformly random
linear order, the expectation of $a(T)$ is the same for all $(n)_{2k}$
sequences $T$, and so it is at most $8k\binom nk/(n)_{2k}$. Let
$\zeta(T)$ be the expectation of $\zeta'(T)$. Taking expectations
in~\eqref{eq-order} and using~\eqref{eq-balanced}, we obtain
\begin{equation}\label{eq-transfer}
 \sum_eD(e)\chi(e)=\sum_T\zeta(T)C(T),\qquad
 \zeta(\tau T)=-\zeta(T),\qquad
 |\zeta(T)|=O_k\Bigl(\frac1{Jn^{2k}}\Bigr).
\end{equation}

We now define the biased filling. For a sequence $T$ of $2k$ distinct
vertices of $V$, let $N(T)$ be the number of segments in the reserved
rows whose pools contain the elements of $T$ in their interiors, so
that $N(\tau T)=N(T)$. We have
\begin{equation}\label{eq-NT}
 N(T)\ge\frac{\eta Bn}{16k} .
\end{equation}
Indeed, when $J$ is large, at least half of the pools contain the
elements of $T$ in their interiors, and all pools have the same number
of rows. The remaining cycles of a reserved row $i$ have $h_i$
vertices, of which $(k-1)m$ are anchors and $o(n)$ belong to
exceptional pieces. By~\eqref{eq-hi}, at least $\eta n/2$ of these
vertices are therefore letters of words in gaps which are not marked,
and a word with $t\ge2k$ letters has
$\lfloor t/(2k)\rfloor\ge t/(4k)$ segments.

In the uniform filling, the letters of a segment of a row with pool $g$
form every sequence of $2k$ distinct vertices of $I_g$ with probability
$1/(s)_{2k}$. Moreover, given the vertices which are not middle letters
and the set of the two middle letters of every segment, the orders of
the middle letters of the segments are independent, and each of the
two orders has probability $1/2$. In the biased filling, a segment
whose letters can form the sequences $T$ and $\tau T$ receives the
sequence $T$ with probability
\begin{equation}\label{eq-bias}
 \frac{1+\epsilon_T}2,\qquad\text{where}\qquad
 \epsilon_T=\frac{Bn(s)_{2k}}{N(T)}\,\zeta(T) .
\end{equation}
This is consistent, since $\epsilon_{\tau T}=-\epsilon_T$
by~\eqref{eq-transfer}. By~\eqref{eq-transfer} and~\eqref{eq-NT}, we
have $|\epsilon_T|=O_k(1/(\eta J))$, so $|\epsilon_T|\le1/2$ when $J$
is large. In the biased filling, the letters of the segment thus form
the sequence $T$ with probability $(1+\epsilon_T)/(s)_{2k}$.

We now verify the three properties of the lemma. For \textup{(iii)},
recall that, in the uniform filling, a sequence of $t$ distinct
vertices of $I_g$ is the word in a given gap with $t_i(z)=t$ with
probability $1/(s)_t$. The bias multiplies this probability by a factor between $1/2$
and $3/2$ for each of the at most $5J/(2k)$ segments of the word, so
\textup{(iii)} holds.

For \textup{(i)}, we determine the effect of the bias on the windows. A
window which contains exactly one of the two middle letters of a
segment consists of the first $k$ or of the last $k$ letters of this
segment. Every other window contains both middle letters or none of
them, for every segment, and so its distribution is the same as in the
uniform filling. If the letters of a segment form the sequence $T$,
then its first $k$ and its last $k$ letters form the two $k$-sets in
$C(T)$. Hence, by~\eqref{eq-bias}, the bias adds to the expected number
of windows equal to $e$ the coefficient of $\chi(e)$ in
\[
 \sum_TN(T)\frac{\epsilon_T}{(s)_{2k}}\,C(T)=Bn\sum_T\zeta(T)C(T)
 =Bn\sum_{e'}D(e')\chi(e'),
\]
where the last equation is~\eqref{eq-transfer}. By~\eqref{eq-D}, the
expected number of windows equal to $e$ in the biased filling is
therefore $Bn(\mu_0(e)+D(e))=B/M_0$.

The windows with anchors and the exceptional windows are not affected
by the bias. By the calculation for~\eqref{eq-balanced}, the windows
with anchors contribute $O_k(B/(JM_0))$ to this expected number, which
is at most $B/(4M_0)$ when $J$ is large. A row has $o(n)$ exceptional
windows without anchors, each of which is equal to $e$ with probability
at most $\binom sk^{-1}$, so these windows contribute $o(1)$. The
exceptional windows with anchors are the boundary windows at the marked
gaps. Such a window can be equal to $e$ only if its anchors are those
of a slot whose anchors lie in $e$ and whose pool contains the other
vertices of $e$ in its interior, and the number of such slots is
bounded. Let $\sigma$ be one of them, with $j$ anchors. In each
reserved row in which $\sigma$ occurs, there is exactly one window
of the type specified by $\sigma$ with these anchors. This window
is exceptional if and only if the gap of $\sigma$ is marked in that
row. For types $R_j$ this follows since the marked gaps of a row
end at the same blocks as before.
By~\eqref{eq-msigma}, there are $o(n^{k-j})$ such rows, and, in each of
them, the $k-j$ letters of the window are the other vertices of $e$
with probability $\binom s{k-j}^{-1}$. Hence, these windows contribute
$o(1)$ as well, and \textup{(i)} follows.

For \textup{(ii)}, consider first an encoding $f$ at a slot $\sigma$
with $j$ anchors. The boundary windows are distributed as in the
uniform filling, so $\mu_f=m_\sigma\binom s{k-j}^{-1}$, which is
$\Omega(1)$ by~\eqref{eq-msigma}. Consider now the internal encoding of
a $k$-subset $e$ of $V$. It describes the windows equal to $e$ which
have no anchors and are not exceptional. By \textup{(i)}, its mass is
at least $3B/(4M_0)-o(1)$, which is $\Omega(1)$, since $B=\Omega(M_0)$.
This completes the proof of Lemma~\ref{lem-law}.

\section{Proofs of Theorem~\ref{thm-list} and
Corollary~\ref{cor-wreath}}\label{sec-deduce}

Both proofs use Theorem~\ref{thm-main} with $\beta=1$.

\begin{proof}[Proof of Theorem~\ref{thm-list}]
Let $\eps$ be given by Theorem~\ref{thm-main} with $\beta=1$, and let
$c=\eps/(2k)$. Let $n$ be admissible and sufficiently large. It
suffices to prove \textup{(ii)}, since \textup{(i)} is the case of an
empty packing. Consider a packing of $a\le cn$ of the factors
$F_1,\dots,F_{M_0}$ in $\K$, and let $H$ be obtained from $\K$ by
deleting the edges of the packing. Every factor is $k$-regular, so $H$
is $k(M_0-a)$-regular by~\eqref{eq-M0}. A set of $k-1$ vertices lies in
at most $k$ edges of a factor, so
\[
 \delta_{k-1}(H)\ge n-k+1-ka\ge(1-\eps)n .
\]
All cycles of the $M_0-a$ factors which are not in the packing have
length at least $k+2$, so~\eqref{eq-density} holds for them with
$\beta=1$. By Theorem~\ref{thm-main}, $H$ has a decomposition into
these factors, which, together with the given packing, is a
decomposition of $\K$ into $F_1,\dots,F_{M_0}$.
\end{proof}

\begin{proof}[Proof of Corollary~\ref{cor-wreath}]
Let $\eps$ be given by Theorem~\ref{thm-main} with $\beta=1$, and let
$0<\eta<\min\{1/4,\eps/2\}$. We first prove \textup{(i)}. Let $H$ be an
$r$-regular $k$-graph on $n$ vertices with
$\delta_{k-1}(H)\ge(1-\eta)n$, where $n$ is sufficiently large, and let
$g=\gcd(n,k)$. Counting the pairs which consist of an edge and one of
its vertices gives $nr=k\,e(H)$, so $k/g$ divides $r$, and we can write
\begin{equation}\label{eq-r}
 r=kM+b\cdot\frac kg,\qquad\text{where }0\le b<g .
\end{equation}
Here, $M\ge1$, since $r\ge2k$ when $n$ is large, as the degree of a
vertex is at least the degree of a $(k-1)$-set which contains it. If $b>0$, then we
choose a tight Hamilton cycle in $H$ and delete from $H$ the edges of
$b$ of its $g$ wreaths. Such a cycle exists by the theorem of R\"odl,
Ruci\'nski and Szemer\'edi~\cite{RRS} mentioned in the Introduction,
since $\delta_{k-1}(H)\ge3n/4$. Let $H'$ be the remaining $k$-graph,
where $H'=H$ if $b=0$. A wreath is $(k/g)$-regular, so $H'$ is
$kM$-regular by~\eqref{eq-r}. A set of $k-1$ vertices lies in at most
$k$ edges of a tight Hamilton cycle, so
\[
 \delta_{k-1}(H')\ge(1-\eta)n-k\ge(1-\eps)n .
\]
By Theorem~\ref{thm-main}, applied with $M$ tight Hamilton cycles as
the factors, $H'$ has a tight Hamilton decomposition. The edges of each
of its cycles are distributed among $g$ wreaths, and, together with the
$b$ wreaths deleted before, we obtain a decomposition of $H$ into
wreaths.

For \textup{(ii)}, we delete from $\K$ the edges of the given wreaths.
The remaining $k$-graph is regular. A set of $k-1$ vertices lies in at
most $k$ edges of a wreath, so the minimum codegree of the remaining
$k$-graph is at least $n-k+1-\eta n/2\ge(1-\eta)n$. Hence,
\textup{(i)} applies to it.
\end{proof}

\section{Proofs of Propositions~\ref{prop-sharp}
and~\ref{prop-codegree}}\label{sec-sharp}

\begin{proof}[Proof of Proposition~\ref{prop-sharp}]
Let $t=k!+1$ and let $n=t(1+qk!)$ for a sufficiently large integer $q$.
Then $t$ divides $n$ and $k!$ divides $n-1$, so
$M_0=(n-1)_{k-1}/k!$ is an integer by~\eqref{eq-M0}, and $n$ is
admissible. Let $V$ be the vertex set of $\K$. We fix a $k$-subset $e$
of $V$ and $k-1$ of its $k$ subsets of size $k-1$, which we call
\emph{chosen}. We construct the factors in two parts. For each of the
$(k-1)(n-k)$ sets $S\cup\{x\}$ such that $S$ is chosen and
$x\in V\setminus e$, we first find a cycle of length $t$ which contains
this set as an edge, in such a way that these cycles are pairwise
edge-disjoint. We then extend each of these cycles to a factor. At the end, we show that the
resulting factors have the required property.

We begin with the cycles. The cycle $Q_{S,x}$ for the set $S\cup\{x\}$
has $t-k$ further vertices, which lie outside $e$, and in its cyclic
order the vertices of $S\cup\{x\}$ are consecutive and $x$ is neither
the first nor the last of them. Since $t\ge2k$, the set $S\cup\{x\}$ is
the only window of $Q_{S,x}$ which contains both the first and the last
of these $k$ vertices. Every other window of $Q_{S,x}$ therefore
contains $x$ and one of the further vertices, or two of the further
vertices, so it has at least two vertices outside $e$. We choose the
further vertices of the cycles such that
\begin{equation}\label{eq-private}
 \text{no two vertices outside $e$ lie together in two of the cycles.}
\end{equation}
Then the cycles are pairwise edge-disjoint. Indeed, the windows
$S\cup\{x\}$ of distinct cycles are distinct, each of them has only one
vertex outside $e$, and no two cycles have a common window with two
vertices outside $e$.

To achieve~\eqref{eq-private}, we construct the cycles one at a time
and choose their further vertices one at a time. Let $D=2(k-1)(t-k)$.
We never choose a vertex which is already a further vertex of $D$
cycles. This rule excludes at most half of the $n-k$ vertices outside
$e$, since the cycles have $(k-1)(n-k)(t-k)=(n-k)D/2$ further vertices
in total. A vertex outside $e$ then lies in at most $D+k-1$ cycles, as
it plays the role of $x$ for $k-1$ of them, and so it lies together
with at most $t(D+k-1)$ vertices in a cycle constructed before. When we
choose a further vertex of $Q_{S,x}$, we also exclude $x$, the further
vertices of $Q_{S,x}$ chosen before, and all vertices which lie
together with one of these in a cycle constructed before. These are at
most $(t-k)(1+t(D+k-1))$ vertices, which is less than $(n-k)/2$ when
$q$ is large. Hence, a choice is always possible,
and~\eqref{eq-private} holds.

We next extend the cycles to factors, one cycle at a time. Consider a
cycle $Q_{S,x}$, and let $V'$ be the set of the $n-t$ vertices outside
it. A $k$-subset of $V'$ is \emph{forbidden} if it is an edge of one of
the cycles $Q_{S',x'}$ or of a factor constructed before. Every vertex
lies in $O_k(n)$ forbidden $k$-sets, and there are $O_k(n^2)$ forbidden
$k$-sets in total. Among all partitions of $V'$ into sets of size $t$,
we take one which has as few parts as possible that contain a forbidden
$k$-set. We claim that no part contains a forbidden $k$-set. Suppose
that some part $Z$ does. We choose $t-1$ further parts uniformly at
random, and we write the vertices of each of these $t$ parts as a row
of an array with $t$ rows and $t$ columns. The columns of the array are
$t$ new parts. A forbidden $k$-set which is contained in a new part has
its vertices in $k$ distinct rows. If it meets $Z$, then the parts of
its other $k-1$ vertices are among the chosen ones, which has
probability $O_k(n^{1-k})$, and $O_k(n)$ forbidden $k$-sets meet $Z$.
If it does not meet $Z$, then the parts of its $k$ vertices are among
the chosen ones, which has probability $O_k(n^{-k})$. Hence, the
expected number of forbidden $k$-sets contained in new parts is
$O_k(n^{2-k})=o(1)$, and, for some choice of the $t-1$ parts, no new
part contains a forbidden $k$-set. Replacing the $t$ old parts by the
new ones then gives a partition which contradicts the choice of the
original one. This proves the claim. We place a tight cycle of length
$t$ on every part. Together with $Q_{S,x}$, these cycles form a factor
which is edge-disjoint from all cycles $Q_{S',x'}$ other than $Q_{S,x}$
and from all factors constructed before.

We have constructed $(k-1)(n-k)$ pairwise edge-disjoint factors all of
whose cycles have length $t$. The $k$-set $e$ is not an edge of any of
them, since $Q_{S,x}$ contains only $k-1$ vertices of $e$ and the other
cycles of its factor contain only one. Suppose that some decomposition
of $\K$ into factors contains all these factors. Then $e$ is an edge of
a tight cycle of another factor of the decomposition. The windows
immediately preceding and following $e$ in the cyclic order meet $e$
in two distinct $(k-1)$-sets. Hence, one of them is of the form
$S\cup\{x\}$ for a chosen $S$ and a vertex $x\in V\setminus e$. This
$k$-set is an edge of $Q_{S,x}$, which is a contradiction.
\end{proof}

\begin{proof}[Proof of Proposition~\ref{prop-codegree}]
Let $V_0,V_1,V_2$ be pairwise disjoint sets of size $a$, where $V_i$
consists of the vertices $v_{i,j}$ with $j\in\Z_a$, and the index $i$
is regarded as an element of $\Z_3$. Let $H$ be the $3$-graph on
$V_0\cup V_1\cup V_2$ which is obtained from the set of all triples
that meet exactly two of the sets $V_0,V_1,V_2$ by deleting the $3a$
triples
\begin{equation}\label{eq-deleted}
 \{v_{i,j},v_{i,j+1},v_{i+1,j}\},\qquad i\in\Z_3,\ j\in\Z_a .
\end{equation}

We first determine the degrees. Before the deletion, every vertex lies
in $2a(a-1)+2\binom a2=3a(a-1)$ triples. Every vertex lies in exactly
three of the triples~\eqref{eq-deleted}, namely in two of them as one
of the two vertices of the same set and in one of them as the third
vertex. Hence, $H$ is regular with vertex degree $3a(a-1)-3$. Before
the deletion, two vertices of the same set lie in $2a$ common triples,
and two vertices of different sets lie in $2a-2$ common triples. Two
vertices lie in at most one of the triples~\eqref{eq-deleted}. Indeed,
two vertices of the same set lie in such a triple only if their second
indices differ by $1$, and then the triple is determined, as $a\ge4$.
For two vertices of different sets, the two sets determine $i$, and the
vertex in $V_{i+1}$ determines $j$. Since some pairs of vertices of
different sets do lie in such a triple, we obtain
$\delta_2(H)=2a-3=2n/3-3$.

We now show that $H$ has no decomposition into tight cycles. For
$x,y\in\Z_3$, let $f(1,2)=1$, let $f(2,1)=-1$, and let $f(x,y)=0$ for
all other pairs, so that $f(y,x)=-f(x,y)$. Every triple which meets
exactly two of the sets has two vertices in a set $V_x$ and one vertex
in a set $V_y$, and its \emph{weight} is the element $f(x,y)$ of
$\Z_3$. Before the deletion, there are as many triples of weight $1$ as
of weight $-1$, and~\eqref{eq-deleted} contains exactly $a$ triples of
weight $1$ and no triple of weight $-1$. Hence,
\begin{equation}\label{eq-types}
 \text{the weights of the edges of $H$ sum to $-a$,}
\end{equation}
which is nonzero in $\Z_3$, since $a$ is not divisible by $3$. On the
other hand, the weights of the edges of every tight cycle in $H$ sum to
$0$. To see this, let $x,y,z\in\Z_3$ be the indices of the sets which
contain three consecutive vertices of the cycle, in this order. Then
\begin{equation}\label{eq-telescope}
 \text{the edge formed by these three vertices has weight
 $f(y,z)-f(x,y)$.}
\end{equation}
Indeed, the edge meets exactly two of the sets, so $(x,y,z)$ is of the
form $(p,p,q)$, $(p,q,p)$ or $(q,p,p)$ with $p\ne q$. The weight of the
edge is $f(p,q)$, and $f(y,z)-f(x,y)$ is equal to $f(p,q)$,
to $f(q,p)-f(p,q)=-2f(p,q)$ and to $-f(q,p)=f(p,q)$ in the three
cases, respectively, which agree in $\Z_3$. The sum of the weights in~\eqref{eq-telescope} over all edges of the
cycle is therefore $0$, which proves the claim. Consequently, if $H$ had a decomposition into tight
cycles, then the weights of its edges would sum to $0$ in $\Z_3$. This
contradicts~\eqref{eq-types}.
\end{proof}

\section{Proofs of Lemmas~\ref{lem-pack}
and~\ref{lem-random}}\label{sec-tools}

In this section, we derive the packing lemma from a theorem of Ehard
and Joos~\cite{EJ} and the completion lemma from a theorem of
Keevash~\cite{KII}. We state both theorems in the form in which we use
them.

The statement of the first theorem requires three definitions. A
vertex $v$ is a \emph{common neighbour} of $(k-1)$-sets
$S_1,\dots,S_a$ in a $k$-graph $G$ if $S_i\cup\{v\}$ is an edge of $G$
for every $i$. Let $G$ have $N$ vertices, let $\eps>0$ and $0<d\le1$,
and let $t$ be a positive integer. We say that $G$ is
\emph{$(\eps,t,d)$-typical} if, for every $1\le a\le t$, any $a$
distinct $(k-1)$-sets of vertices of $G$ have at least
$(1-\eps)d^aN$ and at most $(1+\eps)d^aN$ common neighbours in $G$.
Next, let $\mathcal F$ be a family of $k$-graphs with pairwise disjoint
vertex sets. A \emph{tester} for $\mathcal F$ and $G$ is a pair
$(c,w)$ of the following kind. The first entry is a sequence
$c=(c_1,\dots,c_j)$ of distinct vertices of $G$, where
$1\le j\le k-1$. The second entry is a function $w$ which assigns a
nonnegative real \emph{weight} to every sequence of $j$ distinct
vertices of a member of $\mathcal F$. If $j\ge2$, then we require, in
addition, that $w$ vanishes on every sequence whose vertices do not all
lie in a common edge of this member. We write $w(\mathcal F)$ for the
sum of all these weights. The following special case of
Theorem~1.6 in~\cite{EJ} uses only vertex testers. The original
statement also allows set testers.

\begin{theorem}[Ehard and Joos~\cite{EJ}]\label{thm-EJ}
For every $0<\alpha\le1/k$, there exist positive integers $N_0$ and $t$
and a real number $\eps>0$ such that the following holds for all
$N\ge N_0$ and all $N^{-\eps}\le d\le1$. Suppose that
\begin{enumerate}
\item[\textup{(i)}] $G$ is an $(\eps,t,d)$-typical $k$-graph on $N$
vertices,
\item[\textup{(ii)}] $\mathcal F$ is a family of $k$-graphs with
pairwise disjoint vertex sets which has at most $N^k$ members, each of
which has $N$ vertices and maximum degree at most $1/\alpha$,
\item[\textup{(iii)}] $e(\mathcal F)\le(1-\alpha)e(G)$, where
$e(\mathcal F)$ is the total number of edges of the members of
$\mathcal F$, and
\item[\textup{(iv)}] $\mathcal W$ is a set of at most $N^{\log N}$
testers for $\mathcal F$ and $G$, all of whose weights are at most
$1/\alpha$.
\end{enumerate}
Then there are bijections $\phi_F$ from $V(F)$ to $V(G)$, one for each
$F\in\mathcal F$, such that the $k$-graphs $\phi_F(F)$ are pairwise
edge-disjoint subgraphs of $G$ and such that every tester
$(c,w)\in\mathcal W$ with $c=(c_1,\dots,c_j)$ satisfies
\begin{equation}\label{eq-tester}
 (1-\alpha)\frac{w(\mathcal F)}{N^j}-N^\alpha\le w_\phi(c)
 \le(1+\alpha)\frac{w(\mathcal F)}{N^j}+N^\alpha .
\end{equation}
Here, $w_\phi(c)$ denotes the sum of the weights $w(x_1,\dots,x_j)$
over all $F\in\mathcal F$ and all sequences $(x_1,\dots,x_j)$ of
vertices of $F$ such that $\phi_F(x_i)=c_i$ for every $i$.
\end{theorem}

\begin{proof}[Proof of Lemma~\ref{lem-pack}]
Consider first a single triple $(G,\rho,\mathcal F)$ and a fixed value
$\xi=1/u$, where $u\ge3$ is an integer. We regard the $m$ factors of
$\mathcal F$ as a family of $k$-graphs with pairwise disjoint vertex
sets. By~\eqref{eq-w}, they have
\begin{equation}\label{eq-eF}
 e(\mathcal F)=mN=\frac\rho{1+\xi}\binom Nk
\end{equation}
edges in total, so $m\le N^k$. Let $\alpha$ be a constant such that
$0<\alpha<\min\{\xi^2,1/k\}$, and let $t$ and $\eps$ be the constants
which Theorem~\ref{thm-EJ} provides for $\alpha$. We apply the theorem
to $G_\rho$ with $d=\rho$.

We first check conditions \textup{(i)}, \textup{(ii)} and
\textup{(iii)} of the theorem. Any $a\le t$ distinct $(k-1)$-sets have
at least $N-a(k-1+\Delta_{k-1}(\overline G))$ common neighbours in $G$.
Each of these remains a common neighbour in $G_\rho$ with probability
$\rho^a$, and these events concern disjoint sets of edges for distinct
common neighbours. By Lemma~\ref{lem-conc}\textup{(i)}, with
probability $1-n^{-\omega(1)}$, all such families of $(k-1)$-sets have
$(1+o(1))\rho^aN$ common neighbours in $G_\rho$, so $G_\rho$ is
$(\eps,t,\rho)$-typical. Moreover, $\rho\ge N^{-\eps}$ when $n$ is
large. The degrees of the $(k-1)$-sets in $G_\rho$ add up to
$k\,e(G_\rho)$, so the case $a=1$ gives
\[
 e(G_\rho)\ge(1-\xi^2)\rho\binom Nk\ge\frac{e(\mathcal F)}{1-\alpha},
\]
where the second inequality follows from~\eqref{eq-eF} and
$\alpha<\xi^2\le1/9$. The factors have maximum degree
$k\le1/\alpha$.

We next choose the testers for condition \textup{(iv)}, which control
the degrees of the $(k-1)$-sets in the packing. For each $(k-1)$-set
$S$ of vertices of $G$, we use one tester $(c,w)$. Its sequence $c$ is
an arbitrary ordering of $S$, and its function $w$ assigns to every
sequence of $k-1$ distinct vertices of a member of $\mathcal F$ the
degree of the set of these vertices in this member. These weights are
at most $k\le1/\alpha$, they vanish on the sequences which lie in no
edge, and $w(\mathcal F)=k!\,e(\mathcal F)$, since every edge contains
$k!$ sequences of $k-1$ distinct vertices. There are $O(N^{k-1})$
testers. Since every $\phi_F$ is a bijection, exactly one sequence of
each member of $\mathcal F$ is mapped to $c$, and so $w_\phi(c)$ is the
number of edges of the packing which contain $S$. By the lower bound
in~\eqref{eq-tester} and by~\eqref{eq-eF}, this number is at least
\[
 (1-\alpha)\frac{k!\,e(\mathcal F)}{N^{k-1}}-N^\alpha
 =(1-O(\xi))\rho N
\]
for every $(k-1)$-set $S$. By the case $a=1$ of the above estimate,
every $(k-1)$-set has degree $(1+o(1))\rho N$ in $G_\rho$. Hence,
$\Delta_{k-1}(L)=O(\xi)\rho N$.

It remains to let $\xi$ tend to $0$. For every fixed $u$, the above
holds with high probability for $O(\log^2n)$ triples simultaneously,
since it fails for a single triple with probability
$n^{-\omega(1)}$. We may therefore let $u$ increase with $n$ so slowly
that the conclusion fails for some triple with probability at most
$1/u$. This proves the lemma with $\xi=1/u$.
\end{proof}

Our second tool is Keevash's theorem on decompositions of labelled
complexes (Theorem~3.1 in~\cite{KII}). It is also stated as
Theorem~4.18 in~\cite{K}, where its hypotheses are discussed in
detail. We recall the necessary definitions.
Let $q$ and $D$ be positive integers with $q>k$, let $R=\{1,\dots,q\}$, and
let $U$ be a set of $N$ elements. The elements of $R$ are called
\emph{labels}. A \emph{labelled complex} $\Phi$ on $U$ assigns to every
$B\subseteq R$ a set $\Phi_B$ of injective maps from $B$ to $U$, in
such a way that the restriction of every member of $\Phi_B$ to every
subset $B'$ of $B$ belongs to $\Phi_{B'}$. We write $\Phi_j$ for the
union of the sets $\Phi_B$ with $|B|=j$.

Let $\Sigma$ be a group of permutations of $R$. By a \emph{restriction}
of $\Sigma$, we mean the restriction of a member of $\Sigma$ to a
subset $B$ of $R$, which we regard as an injective map from $B$ to $R$.
We say that $\Phi$ is \emph{$\Sigma$-adapted} if
$\psi\circ\kappa\in\Phi_B$ for every $B\subseteq R$, every restriction
$\kappa$ of $\Sigma$ with domain $B$ and every
$\psi\in\Phi_{\kappa(B)}$. Suppose that this is the case. The
\emph{orbit} of a map $\psi\in\Phi_k$ is the set of all maps
$\psi\circ\kappa$, where $\kappa$ is a restriction of $\Sigma$ whose
image is the domain of $\psi$. The orbits form a partition of $\Phi_k$.

Next, let $\mathcal A$ be a finite set, and suppose that a vector
$\gamma^A_\kappa\in\Z^D$ is given for every $A\in\mathcal A$ and every
restriction $\kappa$ of $\Sigma$ whose domain is a $k$-set. We write
$\gamma$ for this collection of vectors, and we assume that the
collections $\gamma^A$ with $A\in\mathcal A$ are pairwise distinct. For
$A\in\mathcal A$ and $\phi\in\Phi_q$, the \emph{molecule}
$\gamma^A(\phi)$ is the vector in $(\Z^D)^{\Phi_k}$ whose coordinate at
$\phi\circ\kappa$ is $\gamma^A_\kappa$ for every restriction $\kappa$
of $\Sigma$ whose domain is a $k$-set, and whose other coordinates are
zero. An \emph{atom} is a nonzero vector which is obtained from a
molecule by replacing its coordinates outside one orbit by zero. We say
that $\gamma$ is \emph{elementary} if the atoms are linearly
independent. For vectors $G$ and $G'$ in $(\Z^D)^{\Phi_k}$, we write
$G'\le_\gamma G$ if $G-G'$ is a sum of atoms, in which atoms may be
repeated. A \emph{decomposition} of $G$ into molecules is a set of
pairs $(A,\phi)$ with $A\in\mathcal A$ and $\phi\in\Phi_q$ such that
the molecules $\gamma^A(\phi)$ of these pairs sum to $G$.

The theorem has two further hypotheses. The first one concerns
fractional decompositions. Suppose that $\gamma$ is elementary and that
$G$ is an integer linear combination of atoms, and write $G_x$ for the
coefficient of the atom $x$ in this combination, which is determined by
$G$. Let $\mathcal A(G)$ be the set of all pairs $(A,\phi)$ as above
such that $\gamma^A(\phi)\le_\gamma G$. For $c>0$ and $\omega>0$, we
say that $G$ is \emph{$(c,\omega)$-regular} if every pair in
$\mathcal A(G)$ can be assigned a weight which is at least
$\omega N^{k-q}$ and at most $\omega^{-1}N^{k-q}$ such that the
following holds for every atom $x$. The weights of the pairs
$(A,\phi)\in\mathcal A(G)$ for which $x$ is obtained from the molecule
$\gamma^A(\phi)$ sum to at least $(1-c)G_x$ and at most $(1+c)G_x$.

The second hypothesis concerns extensions. Let $h$ be a positive
integer. A \emph{partite map} is a map $\psi$ from a subset $B$ of $R$
to $R\times\{1,\dots,h\}$ such that the first entry of $\psi(i)$ is $i$
for every $i\in B$. Let $\mathcal C$ be a set of partite maps which
contains all restrictions of its members, let $V(\mathcal C)$ be the
union of the images of the members of $\mathcal C$, and let
$Z\subseteq V(\mathcal C)$. Let $\phi$ be an injective map from $Z$
to $U$ such that $\phi\circ\psi\in\Phi$ for every $\psi\in\mathcal C$
whose image is contained in $Z$. A \emph{completion} of
$(\mathcal C,Z,\phi)$ is an injective map $\phi^+$ from
$V(\mathcal C)$ to $U$ which agrees with $\phi$ on $Z$ and satisfies
$\phi^+\circ\psi\in\Phi$ for every $\psi\in\mathcal C$. For
$A\in\mathcal A$ and $\psi\in\Phi_k$, let $\gamma^A(\psi)$ be the
vector in $(\Z^D)^{\Phi_k}$ whose coordinate at $\psi\circ\kappa$ is
$\gamma^A_\kappa$ for every restriction $\kappa$ of $\Sigma$ whose
image is the domain of $\psi$, and whose other coordinates are zero. We
say that $G$ is \emph{$(\omega,h)$-extendable} if the following holds
for every $A\in\mathcal A$, every triple $(\mathcal C,Z,\phi)$ as above
and every set $\mathcal C'$ of members of $\mathcal C$ whose domains
are $k$-sets and whose images are not contained in $Z$. There are at
least $\omega N^{|V(\mathcal C)\setminus Z|}$ completions $\phi^+$ of
$(\mathcal C,Z,\phi)$ such that
$\gamma^A(\phi^+\circ\psi)\le_\gamma G$ for every
$\psi\in\mathcal C'$.

\begin{theorem}[Keevash~\cite{KII}]\label{thm-keevash}
For all positive integers $q>k$ and $D$, there exist $\omega_0>0$
and $N_0$ such that the following holds with $h=2^{50q^3}$ and
$\delta=2^{-10^3q^5}$. Let $N>N_0$, let $N^{-\delta}<\omega<\omega_0$,
and let $0<c\le\omega^{h^{20}}$. Suppose that
\begin{enumerate}
\item[\textup{(i)}] $\Sigma$ is a group of permutations of $R$, and
$\Phi$ is a $\Sigma$-adapted labelled complex on a set of $N$ elements,
\item[\textup{(ii)}] $\gamma$ is an elementary collection of vectors as
above,
\item[\textup{(iii)}] $G\in(\Z^D)^{\Phi_k}$ is an integer linear
combination of molecules, and
\item[\textup{(iv)}] $G$ is $(c,\omega)$-regular and
$(\omega,h)$-extendable.
\end{enumerate}
Then $G$ has a decomposition into molecules.
\end{theorem}

In~\cite{KII}, the regularity condition is stated in terms of the types
of the atoms. That formulation agrees with the one above under the
extendability condition, since every member of $\Phi_k$ is then the
restriction of a member of $\Phi_q$.

We first derive from Theorem~\ref{thm-keevash} a criterion for a fixed
host in the setting of Lemma~\ref{lem-random}, in which labelled
complexes do not appear.

\begin{lemma}[Design criterion]\label{lem-design}
Consider finitely many fixed templates. There is a constant $h$, which
depends only on the templates, such that every host with the following
three properties has a decomposition into the templates.
\begin{enumerate}
\item[\textup{(i)}] \emph{Integer span.} The host satisfies the integer
span condition.
\item[\textup{(ii)}] \emph{Extension.} The following holds for each
template and its clones. Fix any set of requirements. Suppose that some
of the clones have been placed injectively into their classes, and that
$a$ clones have not been placed. Then there are $\Omega(n^a)$ ways to
place these $a$ clones into their classes such that all clones are
placed injectively and every fixed requirement which contains at least
one of the $a$ clones is satisfied.
\item[\textup{(iii)}] \emph{Weights.} The allowed placements can be
assigned weights such that every allowed placement of a template with
$q$ positions has weight $\Theta(n^{k-q})$ and such that, for every
edge of the host, the weights of the allowed placements which contain
this edge sum to $1+o(1)$.
\end{enumerate}
\end{lemma}

\begin{proof}
The proof has four parts. We first modify the templates so that they
have the same positions. We then describe a labelled complex and a
vector $G$ which represent the templates and the host. After this, we
check the hypotheses of Theorem~\ref{thm-keevash}, and finally we
interpret its conclusion.

We begin with the templates. We add isolated positions so that all
templates have the same number of positions in each class and the
total number $Q$ of positions in each template satisfies $Q>k$.
We prove the lemma with $h=2^{50Q^3}$. Every
placement of a template which originally had $q$ positions has
$\Theta(n^{Q-q})$ extensions to the new positions, and we divide its
weight equally among them, which gives weights of order $n^{k-Q}$. The
new positions can always be placed in linearly many ways, and they do
not affect the edge vectors. Hence, conditions \textup{(i)},
\textup{(ii)} and \textup{(iii)} are preserved. We number the positions
so that all templates have the same set $R=\{1,\dots,Q\}$ of positions
and every position lies in the same class for all templates. If two
templates now coincide, then we discard one of them and add the weights
of its placements to those of the other, which again preserves the
three conditions. We may also assume that every class contains a
position, since the vertices of the other classes lie in no possible
edge.

We next describe the objects to which we apply
Theorem~\ref{thm-keevash}. We take $q=Q$, and the labels are the
positions. Let $U$ be the vertex set and let $N=|U|$, so that
$N=\Theta(n)$. For $B\subseteq R$, let $\Phi_B$ be the set of all
injective maps from $B$ to $U$ which map every position into its class.
This defines a labelled complex $\Phi$, and $\Phi_Q$ is the set of
placements. Let $\Sigma$ be the group of all permutations of $R$ which
map every position to a position of the same class. Then $\Phi$ is
$\Sigma$-adapted. Moreover, a bijection between two sets of positions
is a restriction of $\Sigma$ if and only if it maps every position to a
position of the same class. Since the classes are disjoint, it follows
that the orbit of a map $\psi\in\Phi_k$ consists of all members of
$\Phi_k$ with the same image as $\psi$. Let $\mathcal A$ be the set of
templates, let $D$ be the number of colours, and identify the colours
with the standard basis vectors of $\Z^D$. For a template $A$ and a
restriction $\kappa$ of $\Sigma$ whose domain is a $k$-set, let
$\gamma^A_\kappa$ be the colour of the image of $\kappa$ in $A$, and
let $\gamma^A_\kappa=0$ if this image has no colour in $A$. Distinct
templates give distinct collections $\gamma^A$. Finally, for a possible
edge $f$ which consists of a $k$-set $e$ and a colour, let $x_f$ be the
vector in $(\Z^D)^{\Phi_k}$ whose coordinate at every member of
$\Phi_k$ with image $e$ is this colour, and whose other coordinates are
zero. We let
\begin{equation}\label{eq-G}
 G=\sum_fx_f,
\end{equation}
where the sum is over the edges $f$ of the host.

We now determine the molecules and the atoms. Let $\phi$ be a placement
of a template $A$. For every $k$-set $K$ of positions, the maps
$\phi\circ\kappa$ such that $\kappa$ has image $K$ are precisely the
members of $\Phi_k$ with image $\phi(K)$, and the coordinate of the
molecule $\gamma^A(\phi)$ at each of them is the colour of $K$ in $A$,
or zero if $K$ has no colour in $A$. Since $\phi$ is injective, it
follows that
\begin{equation}\label{eq-molecule}
 \gamma^A(\phi)=\sum_fx_f,
\end{equation}
where the sum is over the edges $f$ of the placement $\phi$. The
members of $\Phi_k$ with a given image form an orbit,
so~\eqref{eq-molecule} shows that the atoms are precisely the vectors
$x_f$ for the possible edges $f$. These vectors are linearly
independent, since vectors $x_f$ for distinct $k$-sets have disjoint
supports and distinct colours are distinct basis vectors. Thus,
$\gamma$ is elementary.

The hypotheses on $G$ now follow from conditions \textup{(i)},
\textup{(ii)} and \textup{(iii)} of the lemma. By~\eqref{eq-G}
and~\eqref{eq-molecule}, the linear map which sends the coordinate
vector of every possible edge $f$ to $x_f$ sends the edge vector of the
host to $G$ and the edge vector of every placement to its molecule.
Hence, \textup{(i)} shows that $G$ is an integer linear combination of
molecules. For the regularity, note that, by~\eqref{eq-G}, the
coefficient of an atom $x_f$ in $G$ is $1$ if $f$ is an edge of the
host and $0$ otherwise. By~\eqref{eq-molecule} and the linear
independence of the atoms, a pair $(A,\phi)$ belongs to
$\mathcal A(G)$ if and only if $\phi$ is an allowed placement of $A$,
and $x_f$ is obtained from $\gamma^A(\phi)$ if and only if $f$ is an
edge of $\phi$. The weights in \textup{(iii)} have order $N^{k-Q}$,
they sum to $1+o(1)$ at every atom $x_f$ such that $f$ is an edge of
the host, and no allowed placement contains a possible edge outside the
host. Hence, for every fixed $c>0$, the vector $G$ is
$(c,\omega)$-regular when $\omega$ is sufficiently small and $n$ is
sufficiently large.

For the extendability, let $A$ be a template and let $\psi\in\Phi_k$
have domain $B$. If $B$ has a colour in $A$, then
$\gamma^A(\psi)=x_f$, where $f$ consists of the image of $\psi$ and
this colour, and otherwise $\gamma^A(\psi)=0$. By~\eqref{eq-G}, the
relation $\gamma^A(\psi)\le_\gamma G$ thus holds in the second case,
and it holds in the first case if and only if $f$ is an edge of the
host. Now consider a triple $(\mathcal C,Z,\phi)$ and a set
$\mathcal C'$ as in the definition of extendability. We regard every
member $(i,y)$ of $V(\mathcal C)$ as a clone of the position $i$, so
that every position has at most $h$ clones. A completion is then an
injective placement of these clones into the classes of their positions
which extends $\phi$. A member $\psi$ of $\mathcal C'$ with domain $B$
imposes a condition on the completion only if $B$ has a colour in $A$.
In this case, its image is a requirement, and the condition states that
this requirement is satisfied. Since the image of $\psi$ is not
contained in $Z$, the requirement contains at least one of the
$a=|V(\mathcal C)\setminus Z|$ clones which the completion places.
Hence, \textup{(ii)} provides $\Omega(n^a)$ completions of the required
kind, and this is at least $\omega N^a$ when $\omega$ is sufficiently
small.

It remains to apply the theorem. We fix $\omega$ so small that
$\omega<\omega_0$ and the above bounds hold, and we let
$c=\omega^{h^{20}}$. When $n$ is sufficiently large, we have $N>N_0$
and $N^{-\delta}<\omega$, and the $o(1)$ error in \textup{(iii)} is
smaller than $c$. Theorem~\ref{thm-keevash} then yields a decomposition
of $G$ into molecules. By~\eqref{eq-G}, \eqref{eq-molecule} and the
linear independence of the atoms, every edge of the host is an edge of
exactly one placement of this decomposition, and these placements have
no other edges. Thus, they are allowed, and their restrictions to the
original positions form a decomposition of the host into the templates.
\end{proof}

\begin{proof}[Proof of Lemma~\ref{lem-random}]
Let $h$ be the constant of Lemma~\ref{lem-design}. We show that, with
high probability, every host as in the statement satisfies the
extension and weight conditions of Lemma~\ref{lem-design}. The lemma
then follows from Lemma~\ref{lem-design}.

We first consider the extension condition. Suppose that a clone is to
be placed, and call a vertex a \emph{candidate} if it has the property
in \textup{(i)}. There are $\Omega(n)$ candidates. By \textup{(ii)} and
the independence of the selections, each candidate satisfies all the
requirements of main colours which the clone completes with probability
bounded below. As the candidate varies, each requirement runs through a
line, and a given $k$-subset of $V$ is decoded from a bounded number of
edges of this line. Hence, each of these events is determined by a
bounded number of selections, each of which is involved in a bounded
number of the events. By Lemma~\ref{lem-conc}\textup{(i)}, with
probability $1-n^{-\omega(1)}$, there are $\Omega(n)$ candidates for
which all requirements that the clone completes are satisfied. There
are polynomially many choices for the clones placed before, so, with
high probability, this holds in all cases. If $o(n)$ edges are changed
on every line, then only $o(n)$ of these candidates are lost. Placing
the $a$ clones one at a time, we obtain condition \textup{(ii)} of
Lemma~\ref{lem-design}.

We now turn to the weight condition. For each placement $\phi$ all of
whose edges of auxiliary colours belong to the random host, we define
\[
 y_\phi=w_\phi\prod_f\pi_f^{-1},
\]
where the product is over the edges $f$ of main colours of $\phi$, and
$y_\phi$ is the weight of $\phi$ whenever $\phi$ is allowed. These
weights are $\Theta(n^{k-q})$, since $\pi_f=\Omega(1)$. Fix a host edge
$f$ of an auxiliary colour or a possible edge $f$ of a main colour, and
let $Y_f$ be the sum of $y_\phi$ over the allowed placements $\phi$
which contain $f$. In the second case, we regard $f$ as selected,
whatever the random choice for the $k$-set to which $f$ decodes. By
\textup{(ii)}, no other edge of a placement which contains $f$ decodes
to this $k$-set, and the edges of main colours of a placement are
selected independently. Hence, the expected contribution of $\phi$ to
$Y_f$ is $w_\phi$ in the first case and $w_\phi/\pi_f$ in the second,
and, by \textup{(iii)}, the expectation of $Y_f$ is $1+o(1)$ in both
cases.

We next show that $Y_f$ is concentrated. Changing the selection for
one $k$-subset of $V$ changes $Y_f$ by at most the sum of $y_\phi$
over placements $\phi$ containing $f$ and a second edge encoding
that $k$-subset. Each such sum is $O(1/n)$, since every
other coloured $k$-set of the template contains a position outside the
$k$-set mapped to $f$, and every $k$-subset of $V$ has a bounded number
of encodings. Moreover, these sums add up to $O(1)$. Hence, the sum of
their squares is $O(1/n)$, and the bounded differences inequality shows
that, with high probability, $Y_f$ differs from its expectation by at
most $n^{-1/4}$ for all $f$ simultaneously.

Finally, suppose that $o(n)$ edges are changed on every line. For
each template with $q$ positions, only $o(n^{q-k})$ placements
containing $f$ also contain a changed edge distinct from $f$. Indeed,
for each other coloured $k$-set of the template we can vary one of
its positions outside the $k$-set mapped to $f$. The total weight of
these placements is $o(1)$. We regarded each edge $f$ of a main colour as selected
in the above argument, so the estimate for $Y_f$ is also valid for the
possible edges which are added later. Thus, in the host obtained after
the changes, the weights $y_\phi$ of the allowed placements which
contain a given edge sum to $1+o(1)$, which is condition \textup{(iii)}
of Lemma~\ref{lem-design}.
\end{proof}

\section{Concluding remarks}\label{sec-conclusion}

We conclude with three problems which our results leave open.

The first problem concerns the minimum codegree. The constant $\eps$ in
Theorem~\ref{thm-main} is small, and we have made no attempt to find
the best possible bound on the minimum codegree. For $k=3$,
Proposition~\ref{prop-codegree} shows that a minimum codegree slightly
below $2n/3$ is not sufficient, even for decompositions into tight
cycles of arbitrary lengths. For such decompositions, Piga and
Sanhueza-Matamala~\cite{PS} proved that a minimum codegree of
$(2/3+\gamma)n$ suffices in large $3$-graphs in which every vertex
degree is divisible by $3$, and Lo, Piga and
Sanhueza-Matamala~\cite{LPS} extended this result to every fixed
$k\ge3$ under the assumption that $k$ divides every vertex degree. It
would be interesting to decide whether the same bound suffices for a
tight Hamilton decomposition of a large regular $3$-graph whose vertex
degree is divisible by $3$.

The second problem concerns cycles of length $k+1$.
Theorem~\ref{thm-main} requires that a positive proportion of the
vertices of the factors lie on longer cycles, and the example in the
Introduction shows that this assumption cannot simply be omitted. The
problem of Ehard and Joos~\cite{EJ}, which asks for the factors $F$
such that $\K$ has a decomposition into copies of $F$, therefore
remains open for factors with $0<h(F)=o(n)$.

The third problem is to determine the largest possible value of $c$
in Theorem~\ref{thm-list}\textup{(ii)}. Our proof gives $c=\eps/(2k)$,
while Proposition~\ref{prop-sharp} shows that $c$ must be smaller
than $k-1$.

\section*{Acknowledgments}
Yongchun Lu was partially supported by the Young Science and Technology Talent Cultivation Program for Doctoral Students of the China Association for Science and Technology (CAST).

\section*{Use of generative AI}

Generative AI tools were used to assist in discussing proof strategies, checking proofs, and improving exposition, as well as in formalizing and verifying all results of this paper in Lean (see \url{https://github.com/luyongchun339-shu/The-hypergraph-Oberwolfach-problem-and-the-wreath-conjecture-Lean-4-formalization}). The authors take responsibility for all content of the manuscript.

\end{document}